\documentclass[11pt,a4paper]{amsart}
\usepackage[T1]{fontenc}
\usepackage{lmodern}
\usepackage[margin=27mm,headsep=7mm,footskip=13mm]{geometry}
\usepackage{amsmath,amssymb,amsthm,mathrsfs,mathtools,bm}
\usepackage{enumitem}
\usepackage{microtype,needspace}
\usepackage[unicode,hidelinks,bookmarksnumbered,hypertexnames=false]{hyperref}
\allowdisplaybreaks[2]
\newtheoremstyle{paper}{8pt plus 2pt minus 1pt}{8pt plus 2pt minus 1pt}{\normalfont}{0pt}{\bfseries}{.}{0.6em}{}
\theoremstyle{paper}
\newtheorem{theorem}{Theorem}[section]
\newtheorem{corollary}[theorem]{Corollary}
\newtheorem{lemma}[theorem]{Lemma}
\newtheorem{proposition}[theorem]{Proposition}
\newtheorem{definition}[theorem]{Definition}
\newtheorem{remark}[theorem]{Remark}
\numberwithin{equation}{section}
\setlist[enumerate]{leftmargin=2.5em,label=\textup{(\arabic*)},itemsep=4pt,topsep=4pt,parsep=0pt}
\title[Strongly Isotropic Minimal Two-Spheres]{Strongly Isotropic Minimal Two-Spheres of Constant Curvature in Complex Hyperquadrics and Quaternionic Projective Spaces}
\author{Xiaoxiang Jiao}
\address{School of Mathematical Sciences, University of Chinese Academy of Sciences}
\email{xxjiao@ucas.ac.cn}
\author{Zonghao Jie}
\address{School of Mathematical Sciences, University of Chinese Academy of Sciences}
\email{jiezonghao23@mails.ucas.ac.cn}
\thanks{This work was supported by the National Natural Science Foundation of China (Grant No. 12371055).}
\date{}

\begin{document}
\begin{abstract}
We classify linearly full, irreducible, strongly isotropic conformal minimal two-spheres of constant Gaussian curvature in complex hyperquadrics and quaternionic projective spaces. In quadrics, the harmonic sequence splits into two orthogonal rank-one chains, yielding models from Veronese sequences or real Bor\r{u}vka spheres. The split quaternionic models arise from Veronese sequences; the nonsplit models are orbits in two odd-degree irreducible \(SU(2)\)-modules with uniquely determined mixing coefficients. Homogeneity and total unramifiedness follow without either being assumed. Up to ambient \(O(n+2)\) or \(Sp(n+1)\) transformations, respectively, and conformal or anticonformal reparametrizations, there are exactly \(m-1\) irreducible classes in \(Q_{2m}\), \(m\geq2\), and \(n-1\) in \(\mathbb{HP}^n\), \(n\geq2\), and no such irreducible immersions in other dimensions. Together with our finite-isotropy results and the known reducible-case structure theorems, this yields an exhaustive algebraic model classification of all constant-curvature conformal minimal two-spheres in both targets, with necessary and sufficient embedding conditions.
\end{abstract}
\maketitle

\section{Introduction}\label{sec:introduction}

The classification of minimal two-spheres of constant Gaussian curvature is a central problem in the geometry of harmonic maps into compact symmetric spaces. Calabi's rigidity theorem for minimal two-spheres in Euclidean spheres \cite{Calabi1967} provides a classical model for this problem. In complex projective space, the results of Bando and Ohnita \cite{BandoOhnita1987} and Bolton, Jensen, Rigoli, and Woodward \cite{BoltonEtAl1988} identify linearly full constant-curvature minimal two-spheres with members of the Veronese sequence. In higher-rank Grassmannians, the corresponding problem is more delicate: the harmonic sequence has several interacting directions, and the metric of the original immersion does not in general determine the metric of each constituent line.

Complex hyperquadrics and quaternionic projective spaces provide two closely related settings in which this difficulty occurs. Both admit a realization, up to the oriented double cover in the quadric case, as fixed loci of antiunitary symmetries of a rank-two complex Grassmannian. The distinction is that the antiunitary map squares to \(I\) in the real case and to \(-I\) in the quaternionic case. Their harmonic two-spheres can be constructed by the methods of Wolfson and Bahy-El-Dien and Wood \cite{Wolfson1986,BahyWood1989,BahyWood1991}, within the general theory of harmonic maps into complex Grassmannians \cite{BurstallWood1986,Wolfson1988}. A survey of the constant-curvature classification problems in these spaces is given in \cite{JiaoJieZhao2025}.

\paragraph{Relation with earlier work.}
The representation-theoretic constructions of homogeneous minimal
spheres go back, in particular, to Ohnita \cite{Ohnita1990}.
The models used here occur in the homogeneous classifications of
Peng, Wang, and Xu \cite{PengWangXu2016}, Fei and He \cite{FeiHe2017},
and Fei, Peng, and Xu \cite{FeiPengXu2020}; they are recalled in
Subsections~\ref{sec:prelim-boruvka}--\ref{sec:prelim-homogeneous-models}.

For quadrics, Jiao and Li \cite[Proposition~3.1]{JiaoLi2017} reduce
linearly full reducible constant-curvature maps to a real middle
projective harmonic line with a constant line, or a holomorphic real
mixed pair. Their finite-order irreducible classification
\cite[Proposition~4.3 and Theorem~4.6(iii)]{JiaoLi2017} assumes total
unramifiedness and isotropy order at least \(N-5\) in
\(G_2(\mathbb R^N)\). The analogous higher-dimensional finite-order
result of He and Jiao \cite[Proposition~4.3 and Theorem~4.4(iii)]{HeJiao2015}
requires order \(2n-2\) and total unramifiedness in \(\mathbb{HP}^n\).
The strongly isotropic reducible quaternionic families are known
\cite[Propositions~3.1--3.2 and Theorem~4.4(i)]{HeJiao2015}.
The low-dimensional irreducible strongly isotropic models in \(Q_4\)
and \(\mathbb{HP}^2\) were already identified in
\cite[Theorem~5.7(iii), arXiv:1911.05383v1]{JiaoLiLi2021} and
\cite[Proposition~4.10 and Theorem~4.12(ii)]{HeJiao2014}.
Chi, Xie, and Xu \cite{ChiXieXu2021} study spheres minimal both in the
quadric and in its ambient projective space, a condition not imposed here.

Our finite-isotropy papers \cite{JieJiaoQuadric2026,JieJiaoQuaternionic2026}
identify the replacement towers with Veronese Frenet data, without
assuming unramifiedness. The quadric result treats irreducible maps;
the quaternionic result also includes reducible finite-order maps.
The principal contribution of the present paper is to force homogeneity,
total unramifiedness, and the precise congruence classification in the
remaining strongly isotropic irreducible case. Combining the results
with the known reducible-case structure theorems gives Theorem~\ref{thm:all-models}:
the model families are exhaustive and their algebraic embedding
conditions necessary and sufficient, including non-linearly-full maps.
The residual finite-order Gram parameter spaces are not enumerated up
to reparametrization and congruence. Jiao and Li \cite{JiaoLiQ6_2024}
study reducible constant-curvature spheres in \(Q_6\), including
noncongruent models of the same curvature. Jiao, Xu, and Xin
\cite{JiaoXuXin2022} study the skew-symmetric matrix parameters for
quaternionic spheres obtained from horizontal holomorphic curves,
including nonhomogeneous examples. These results illustrate the role of
the remaining algebraic embedding parameters in the finite-isotropy
classification.

\paragraph{Main result.}
Let \(f:S^2\to Q_n\) or \(f:S^2\to\mathbb{HP}^n\) be a linearly full conformal minimal immersion of constant Gaussian curvature. We assume that the associated complex two-plane map \(E\) is irreducible, meaning that its first forward second fundamental form has generic complex rank two, and strongly isotropic, meaning that every noncentral member of its two-sided Gauss sequence is orthogonal to \(E\). Images in this sequence are saturated, meaning that the generic image subbundles extend across isolated rank drops. We do not assume that the differential maps have maximal rank at every point, that the harmonic sequence geometrically splits (decomposes orthogonally into two connection- and arrow-compatible rank-one chains), or that the immersion is homogeneous.

The principal result is Theorem~\ref{thm:unified-irreducible-classification}, which gives all such immersions up to ambient congruence and conformal reparametrization, including reversal of orientation on the domain. The main conclusions can be summarized as follows.
\begin{enumerate}
\item For \(Q_n\), the dimension must be \(n=2m\) with \(m\geq2\). The harmonic sequence is geometrically split. The conjugate and real types have curvatures, respectively,
\[
 \frac{2}{m+2\ell(m-\ell)},\qquad
 \frac{2}{\ell(\ell+1)+(m-\ell)(m-\ell+1)},
 \qquad 1\leq\ell\leq\lfloor m/2\rfloor.
\]
The two types coincide exactly at \(m=2\ell\), giving \(m-1\) distinct congruence classes.
\item For \(\mathbb{HP}^n\), \(n\geq2\), the geometrically split family consists of quaternionic pairs of projective Veronese lines, with curvature
\[
 \frac{4}{n+2\ell(n-\ell)},\qquad
 1\leq\ell\leq\lfloor n/2\rfloor.
\]
The nonsplit family consists of homogeneous orbits in
\(\mathcal H_{2a-1}\oplus \mathcal H_{2b-1}\), where \(\mathcal H_d=\operatorname{Sym}^d\mathbb C^2\), with curvature
\[
 \frac{4}{a^2+b^2-1},\qquad
 a,b\in\mathbb Z_{>0},\quad a+b=n+1,\quad b-a\geq2.
\]
The two families are disjoint and give \(n-1\) distinct congruence classes in total.
\end{enumerate}
These counts refer to linearly full irreducible strongly isotropic
immersions. Including the reducible cases, the numbers become \(m+1\)
in \(Q_{2m}\) and \(n+1\) in \(\mathbb{HP}^n\), for \(m,n\geq1\);
see Corollary~\ref{cor:strong-count} and Table~\ref{tab:strong-count}.
The quadric curvature here is measured in the real Grassmannian normalization, in which the quadric metric is twice the induced Fubini--Study metric. The quaternionic curvature uses the metric of quaternionic sectional curvature \(4\). The precise conventions are fixed in Section~\ref{sec:preliminaries}. All the immersions in the classification are homogeneous, and every nonterminal outward Gauss arrow is unramified. The theorem includes the converse constructions and the complete two-sided Gauss sequences.
Theorem~\ref{thm:all-models} combines it with the
earlier results to give a complete list of algebraic model families,
including reducible and non-linearly-full immersions. Branched target
maps are not considered.

\paragraph{The rigidity mechanism.}
The starting point is the finite orthogonal Gauss flag and its negative half \(F\), which is an ambient holomorphic isotropic subbundle. If \(p_F\) is a primitive homogeneous Pl\"ucker lift of degree \(D\), constant curvature gives a common spherical coordinate and the normalization
\[
 \|p_F(\xi_0,\xi_1)\|^2
   = (|\xi_0|^2+|\xi_1|^2)^D.
\]
The projection onto the central bundle is consequently polynomial after pullback to the unit Hopf sphere \(S^3\). The coordinate ring of this sphere has an additive degree filtration, and the resulting degree estimates allow us to extract rigidity from the harmonic map equations without discarding the zeros of the original Gauss arrows.

In the real case, the symmetric bilinear form on the central rank-two quotient singles out two isotropic lines. Their maximal isotropic extensions satisfy a product identity for their Pl\"ucker norms. Polynomial factorization yields round norms for each extension separately and provides a unit polynomial frame. Degree and weight considerations then force the harmonic sequence to split. A synchronized projective rigidity argument identifies the split chains in a single spherical coordinate; the real structure leads to the two quadric normal forms.

In the quaternionic case, every complex line in the central quotient is isotropic for the alternating form, so there is no analogous distinguished pair of extensions. A parallel complex line in the central connection suffices to obtain a geometric splitting and hence the split Veronese family. In the absence of such a line, we use a non-unit polynomial frame to control the coupling. The central and adjacent spectral invariants, together with a leading-degree determinant argument, force the relevant connection matrices to be constant on the Hopf sphere. Their integration gives an \(SU(2)\)-equivariant realization of the immersion. The weight-one equations then determine the two irreducible summands and the mixing coefficients of the nonsplit model. Thus homogeneity is a conclusion of the rigidity argument, rather than an input to the classification.

\paragraph{Organization.}
Section~\ref{sec:preliminaries} fixes the geometric, metric, and harmonic-sequence conventions and recalls the standard homogeneous models. Section~\ref{sec:common} develops the common flag, Pl\"ucker, and Hopf-sphere identities. Section~\ref{sec:projective} proves the projective rigidity of split chains in a common coordinate. Section~\ref{sec:real} treats the real structure and classifies the quadric models. Section~\ref{sec:split} establishes the split quaternionic classification, while Section~\ref{sec:nonsplit} proves rigidity, homogeneous reconstruction, and the classification of nonsplit quaternionic immersions. Section~\ref{sec:classification} collects the strong-isotropy rigidity results, and Section~\ref{sec:all-models} combines them with the earlier classifications to obtain an exhaustive algebraic model description.

\section{Preliminaries}\label{sec:preliminaries}
The following conventions will be used for both target spaces. For the harmonic-sequence description in the real and quaternionic settings, we refer to \cite{BahyWood1989,BahyWood1991,Wolfson1988}. The preliminary sections of \cite{JieJiaoQuadric2026,JieJiaoQuaternionic2026} use analogous constructions in the finite-isotropy setting. Our notation for the Hermitian product and ambient dimensions is fixed below.

\subsection{Real and quaternionic models in a complex Grassmannian}\label{sec:prelim-models}
Let \(V\) be a finite-dimensional complex Hermitian vector space, identified with \(\mathbb C^N\) by an orthonormal basis. Throughout, the Hermitian product is
\[
 H(s,t)=s^*t,\qquad \|s\|^2=H(s,s),
\]
linear in the second variable. The adjoint of a complex linear map is denoted by \({}^*\). We write \(\operatorname{Gr}_k(V)\) for the Grassmannian of complex \(k\)-planes. For a subspace \(U\), let \(P_U\) be its Hermitian orthogonal projection. In the projection realization,
\[
 \operatorname{Gr}_k(V)=\{P\in\operatorname{End}_{\mathbb C}(V):
       P=P^*,\ P^2=P,\ \operatorname{tr}P=k\}.
\]
If \(Y\) is any orthonormal frame of \(U\), then \(P_U=YY^*\). We use the invariant metric
\begin{equation}\label{eq:prelim-projection-metric}
 g_G(\dot P_1,\dot P_2)=\tfrac12\operatorname{tr}(\dot P_1\dot P_2).
\end{equation}
In rank one this is the Fubini--Study metric \(g_{\rm FS}\) of holomorphic sectional curvature \(4\). All orthogonal complements without a subscript are Hermitian orthogonal complements.

An antiunitary map \(\sigma:V\to V\) is an antilinear isometry, so that \(H(\sigma s,\sigma t)=H(t,s)\). In this paper \(\sigma^2=\varepsilon I\), with \(\varepsilon=1\) or \(-1\). Define the complex bilinear form
\begin{equation}\label{eq:prelim-bilinear}
 B_\sigma(s,t)=H(\sigma s,t),\qquad
 B_\sigma(t,s)=\varepsilon B_\sigma(s,t).
\end{equation}
It is nondegenerate; it is symmetric when \(\varepsilon=1\) and alternating when \(\varepsilon=-1\). A subspace \(U\) is \(B_\sigma\)-isotropic if \(B_\sigma(U,U)=0\). Its bilinear orthogonal complement is \(U^{\perp_{B_\sigma}}=(\sigma U)^\perp\). For any smoothly varying section \(s\) in a complex coordinate, antilinearity and constancy of \(\sigma\) imply
\[
 \partial(\sigma s)=\sigma\bar\partial s,\qquad
 \bar\partial(\sigma s)=\sigma\partial s.
\]
Here \(\partial=\partial_z\) and \(\bar\partial=\partial_{\bar z}\) denote the coordinate derivatives.

\paragraph{The complex quadric.}
Take \(V=\mathbb C^{n+2}\) and let \(C\) be ordinary complex conjugation. We write \(\bar s=Cs\) and \(B=B_C\), so \(B(s,t)=s^{\mathsf T}t\). The complex quadric is
\[
 Q_n=\{[v]\in\mathbb{CP}^{n+1}:B(v,v)=0\}.
\]
If \(v=a+ib\neq0\), with \(a,b\in\mathbb R^{n+2}\), then \(B(v,v)=0\) is equivalent to \(a\perp b\) and \(\|a\|=\|b\|\). Thus \([v]\) determines the real two-plane spanned by \(a,b\), oriented by the ordered basis \((a,b)\). This oriented plane, rather than the basis itself, is independent of the nonzero representative \(v\). Conversely an oriented orthonormal pair \((a,b)\) determines \([a+ib]\). This gives the identification \(Q_n\cong G_2^+(\mathbb R^{n+2})\). Forgetting the orientation gives the two-sheeted covering of the unoriented real Grassmannian; see \cite{Wolfson1986,BahyWood1989}.

For the isotropic line \(L=\mathbb Cv\), the associated complexified plane and its projection are
\[
 E=L\oplus\bar L,\qquad P_E=P_L+P_{\bar L}.
\]
Here the two summands are orthogonal because \(B(v,v)=0\). The unoriented real Grassmannian is the fixed set of \(U\mapsto CU\) on \(\operatorname{Gr}_2(V)\). The metric \(g_Q\) on \(Q_n\) is the lift of \(g_G\) under the covering. In terms of the inclusion \(\iota:Q_n\hookrightarrow\mathbb{CP}^{n+1}\), it satisfies
\begin{equation}\label{eq:prelim-quadric-metric}
 g_Q=2\iota^*g_{\rm FS}.
\end{equation}
Indeed, for a local unit lift \(v\), differentiation of \(B(v,v)=0\) shows that \(dv\) is orthogonal to \(\bar v\), and the two terms of \(dP_E=dP_L+dP_{\bar L}\) have zero cross pairing in \eqref{eq:prelim-projection-metric}. The two projective contributions have the same metric. In particular, the curvature denoted by \(K_G\) in the real case is the curvature for \(g_Q\), not for the induced projective metric \(\iota^*g_{\rm FS}\). A map from the simply connected sphere into the unoriented Grassmannian has exactly two lifts to \(Q_n\), interchanged by conjugating \(L\); we retain the orientation in the congruence problem.

\paragraph{Quaternionic projective space.}
Take \(V=\mathbb C^{2n+2}\) and fix an antiunitary \(J\) with \(J^2=-I\). We write \(\omega=B_J\). Since \(\omega(v,v)=0\), a nonzero \(v\) is orthogonal to \(Jv\). A quaternionic line is represented by the complex two-plane \(E=\operatorname{span}_{\mathbb C}\{v,Jv\}\). Thus \(\mathbb{HP}^n\) is identified with the \(J\)-invariant locus in \(\operatorname{Gr}_2(V)\). The twistor projection
\[
 \pi_{\rm tw}:\mathbb{CP}^{2n+1}\longrightarrow\mathbb{HP}^n,
 \qquad L\longmapsto L\oplus JL
\]
has fiber the projective space of complex lines in \(E\). Its horizontal tangent vectors at \([v]\), represented by derivatives of a unit lift, are those whose normal-to-\(L\) part is orthogonal to \(Jv\). Equivalently, a smooth line lift \(L=\mathbb Cv\) is horizontal if \(\omega(v,\partial v)=\omega(v,\bar\partial v)=0\). The standard quaternionic metric \(g_{\mathbb H}\) is the one for which this twistor projection is a Riemannian submersion; it has quaternionic sectional curvature \(4\). For a horizontal tangent vector, the two line projections contribute equally to \(g_G\), just as in the real case. Consequently
\begin{equation}\label{eq:prelim-quaternionic-metric}
 g_{\mathbb H}=\tfrac12g_G,\qquad K_{\mathbb H}=2K_G
\end{equation}
for an immersed surface, in agreement with \cite{BahyWood1991,JieJiaoQuaternionic2026}. No horizontal twistor lift is assumed to exist for the maps studied here.

\paragraph{Curvature normalizations.}
For an immersed surface, constant metric rescaling gives
\[
 K_Q=K_G,\qquad K_{\iota^*g_{\rm FS}}=2K_Q,\qquad K_{\mathbb H}=2K_G,
\]
where the first two equalities refer to quadrics and the last to
quaternionic projective spaces. In particular, the quadric convention in \cite[Section~2(A)]{JiaoLi2017}
agrees with \(g_Q\), whereas the projective metric used in
\cite[equations~(4.6)--(4.7)]{PengWangXu2016} is
\(\iota^*g_{\rm FS}=\tfrac12g_Q\).
The quaternionic Grassmannian convention in
\cite[Section~2(A)]{HeJiao2014}, \cite[Section~2]{HeJiao2015}, and \cite[Section~2]{FeiHe2017}
gives curvatures \(K_G\), rather than \(K_{\mathbb H}\).
The quaternionic metric in \cite{FeiPengXu2020} agrees with
\(g_{\mathbb H}\).

Both fixed loci above are totally geodesic, since \(U\mapsto\sigma U\) is an isometric involution of \(\operatorname{Gr}_2(V)\). In the real case the oriented double cover is locally isometric to the fixed locus. A harmonic map into either target can therefore be treated as a harmonic complex Grassmannian map, and constant rescaling of the target metric does not affect harmonicity. The target transformations used below are the real orthogonal group \(O(n+2)\) and the quaternionic unitary group \(Sp(n+1)=\{A\in U(2n+2):AJ=JA\}\), respectively.

\subsection{Induced connections and saturated Gauss transforms}\label{sec:prelim-gauss}
Let \(M\) be a Riemann surface, and denote its canonical line bundle by \(K_M\). A smooth map to \(\operatorname{Gr}_k(V)\) will also be denoted by its tautological subbundle \(U\) of the trivial bundle \(M\times V\). Its induced Hermitian connection is \(\nabla^U=P_Ud\). On a Riemann surface the \((0,1)\)-part of this connection defines a holomorphic structure, with respect to which \(\nabla^U\) is the Chern connection. An induced-holomorphic section satisfies \(P_U\bar\partial s=0\); the stronger condition \(\bar\partial s=0\) is holomorphicity in the trivial ambient bundle. The subbundle \(U\) is itself holomorphic in the ambient bundle precisely when \((I-P_U)\bar\partial|_U=0\).

For mutually orthogonal smooth subbundles \(U,W\), write the local coefficients of the second fundamental forms as
\[
 A'_{U,W}s=P_W\partial s,\qquad A''_{U,W}s=P_W\bar\partial s.
\]
We set \(A'_U=A'_{U,U^\perp}\) and \(A''_U=A''_{U,U^\perp}\). These are tensorial in \(s\). Intrinsically, \(A'_U\,dz\) takes values in \(\operatorname{Hom}(U,U^\perp)\otimes K_M\). Differentiating the orthogonality of sections gives
\begin{equation}\label{eq:prelim-adjoints}
 A''_{W,U}=-(A'_{U,W})^*,\qquad
 A'_{W,U}=-(A''_{U,W})^*.
\end{equation}
When a connection acts on a homomorphism, it is the induced connection on the Hom bundle. In particular, writing \(D\) for this connection, harmonicity of \(U\) is equivalent to \(D_{\bar z}A'_U=0\), or equivalently \(D_zA''_U=0\). The forward form is therefore holomorphic with respect to the induced structures. These facts, as well as preservation of harmonicity under the Gauss transforms, are standard in the harmonic-sequence theory of \cite[Section~2(B), Proposition~2.3]{BurstallWood1986} and \cite{Wolfson1988}; the local equations needed in the present setting are also derived in Lemma~\ref{lem:common-gauss-flag}.

Define the Gauss transforms by
\begin{equation}\label{eq:prelim-gauss-transforms}
 G'(U)=\operatorname{im}_{\rm sat} A'_U,\qquad
 G''(U)=\operatorname{im}_{\rm sat} A''_U.
\end{equation}
Here \(\operatorname{im}_{\rm sat}\) denotes the extension of the generic image as a smooth subbundle of constant rank. More precisely, for a holomorphic bundle map, its image sheaf is saturated in the target: the quotient by the saturated image has no torsion. Locally over a disc one can use holomorphic frames and the elementary divisor form of the matrix over the ring of germs of holomorphic functions. Removing the vanishing factors from the nonzero diagonal entries leaves a locally free image of the generic rank, agreeing with the image off the isolated rank-drop set. This describes the unique extended subbundle. For the backward form one uses the conjugate construction. The differential itself is not divided by the vanishing factors; its actual rank and norm can still drop at those points.

For a harmonic map define its two-sided sequence by
\[
 E_0=E,\qquad E_j=G'(E_{j-1}),\qquad E_{-j}=G''(E_{1-j})\quad(j\geq1).
\]
A transform of the zero bundle is set equal to zero. Along either outward sequence the ranks are nonincreasing. The standard reverse-transform inclusions are \(G''G'(U)\subset U\) and \(G'G''(U)\subset U\); when the first transform has the same rank as \(U\), the corresponding inclusion is an equality. We will use the inclusions rather than presuppose invertibility at rank changes. For a \(\sigma\)-invariant initial bundle, the antilinear identities in Subsection~\ref{sec:prelim-models} give
\begin{equation}\label{eq:prelim-reversal}
 \sigma E_j=E_{-j}.
\end{equation}
In particular, the first forward and backward transforms have equal rank.

We use the following terminology. A map into either rank-two model is \emph{irreducible} if the generic rank of \(A'_E\) is two. The isotropy order is
\[
 r_{\rm iso}=\sup\{q\in\mathbb Z_{\geq0}: E_j\perp E_0\text{ for }1\leq j\leq q\}.
\]
It is \emph{strongly isotropic} if \(r_{\rm iso}=\infty\), with zero layers included after termination. By \eqref{eq:prelim-reversal} and \(\sigma E_0=E_0\), this is equivalent to \(E_j\perp E_0\) for every \(j\ne0\). Irreducibility alone does not imply strong isotropy. A nonterminal outward Gauss arrow is \emph{unramified} if the actual homomorphism has its generic rank at every point. In local orthonormal frames on a forward arrow of target rank \(b>0\), with matrix \(\Omega\), this is equivalent to the nowhere-vanishing of
\[
 \det(\Omega\Omega^*)\,|dz|^{2b}.
\]
The tensor density is independent of the chosen coordinate and unitary frames. \emph{Total unramifiedness} means that all nonterminal arrows in both outward sequences are unramified. These notions follow the harmonic-sequence conventions in \cite{BahyWood1989,BahyWood1991,JieJiaoQuadric2026,JieJiaoQuaternionic2026}. Saturation does not imply total unramifiedness.

The map is \emph{linearly full} if no proper constant real (respectively,
quaternionic) subspace contains its planes (respectively, lines).
Equivalently, the smallest constant complex subspace containing all
fibers of \(E\) is \(V\), since this span is \(\sigma\)-invariant.
For a nonconstant map, \(E_1\perp E_0\) by definition. If the isotropy
order is finite, it is a positive odd integer for quadrics and a
positive even integer for quaternionic projective spaces; see
\cite[Lemma~2.5(ii)]{JieJiaoQuadric2026} in the real case, and
\cite[Proposition~3.2]{BahyWood1991} and
\cite[Lemma~2.7(ii)]{JieJiaoQuaternionic2026} in the quaternionic case.
In particular, order zero never occurs.

\begin{definition}[Congruence conventions]\label{def:congruence}
In this paper congruence allows constant ambient transformations in
\(O(n+2)\) for quadrics and \(Sp(n+1)\) for quaternionic projective
spaces, and conformal or anticonformal automorphisms of \(S^2\).
Both oriented lifts of a real two-plane map are considered.
\end{definition}

\subsection{Metric, curvature, and the sphere coordinate}\label{sec:prelim-curvature}
For a projection \(P=P_U\), differentiating \(P^2=P\) shows that \(dP\) has only off-diagonal blocks relative to \(U\oplus U^\perp\). Its \(\partial\)-derivative has blocks \(A'_U\) and \((A''_U)^*\). Hence, for a conformal map, the pullback of \eqref{eq:prelim-projection-metric} is
\begin{equation}\label{eq:prelim-energy}
 g_G(U)=e_G|dz|^2,\qquad
 e_G=\operatorname{tr}((\partial P)(\bar\partial P))
     =\|A'_U\|_{\rm HS}^2+\|A''_U\|_{\rm HS}^2.
\end{equation}
The squared Hilbert--Schmidt norm is \(\|A\|_{\rm HS}^2=\operatorname{tr}(A^*A)\). The Hopf differential is the \((2,0)\)-part of the pullback metric; in this projection realization its local coefficient is \(\tfrac12\operatorname{tr}((\partial P)^2)\). For a \(\sigma\)-invariant bundle, antiunitarity identifies the two normal forms, so \(e_G=2\|A'_U\|_{\rm HS}^2\).

We write \(\mathcal D=\partial\bar\partial\). The curvature endomorphism is taken in the order \((\partial_{\bar z},\partial_z)\):
\begin{equation}\label{eq:prelim-curvature-identity}
 R_U=[\nabla^U_{\bar z},\nabla^U_z]
     =P_U[\bar\partial P_U,\partial P_U]P_U\big|_U
     =(A'_U)^*A'_U-(A''_U)^*A''_U.
\end{equation}
The projection formula follows by differentiating \(\nabla^U=P_Ud\); the last equality uses the off-diagonal blocks of the derivatives. In a local induced-holomorphic frame with column matrix \(\mathbf s\), put \(G=\mathbf s^*\mathbf s\). The \((1,0)\) Chern connection matrix is \(G^{-1}\partial G\). Taking the trace of its curvature gives
\begin{equation}\label{eq:prelim-trace-curvature}
 \mathcal D\log\det G=\operatorname{tr}R_U
       =\|A'_U\|_{\rm HS}^2-\|A''_U\|_{\rm HS}^2.
\end{equation}
This is the local determinant curvature formula for the actual connection, including points at which the forms vanish. Our degree convention is \(\deg U=\deg\det U=-\pi^{-1}\int_M\operatorname{tr}R_U\,dx\,dy\) for a compact Riemann surface, where the integrand is interpreted as a global density. In particular an ambient holomorphic line of projective degree \(d\) has bundle degree \(-d\).

We identify \(S^2\) with \(\mathbb{CP}^1\); an affine coordinate is denoted by \(z=x+iy\), with \(\zeta=1/z\) at infinity. The metric and curvature conventions on this sphere are
\[
 g_0=\frac{|dz|^2}{(1+|z|^2)^2},\qquad
 K(e|dz|^2)=-\frac{2}{e}\mathcal D\log e,\qquad K(g_0)=4.
\]
For a conformal immersion, harmonicity is equivalent to minimality. The Hopf differential of any harmonic map from a Riemann surface is holomorphic; on \(S^2\) it vanishes because \(K_{S^2}\simeq\mathcal O(-2)\). Thus a harmonic two-sphere is weakly conformal, though it can have branch points. We assume that the target map is an immersion, not merely a branched map. A smooth constant-curvature metric on the sphere has positive curvature by Gauss--Bonnet and is isometric, after a conformal choice of spherical coordinate, to \(c g_0\), with \(c>0\) and curvature \(4/c\). The chosen coordinate is common to all components of a given immersion. See \cite{BairdWood2003} for the underlying harmonic-map and submersion geometry.

\subsection{Holomorphic flags, Pl\"ucker lifts, and ramification}\label{sec:prelim-plucker}
For an ambient holomorphic subbundle \(F\subset S^2\times V\) of rank \(k\), the Pl\"ucker map is the holomorphic projective line \(\det F\subset S^2\times\bigwedge^k V\). The exterior power is equipped with the induced Hermitian product, so that \(\|s_1\wedge\cdots\wedge s_k\|^2=\det(H(s_i,s_j))\). If \(\mathbf s\) is an ambient holomorphic frame of \(F\), then \(A''_F=0\); formula \eqref{eq:prelim-trace-curvature} therefore computes the squared norm of the forward form by differentiating the logarithm of this Gram determinant.

Every holomorphic projective curve on \(\mathbb{CP}^1\) admits a primitive polynomial lift in the affine coordinate: clear denominators in rational projective coordinates and divide out their common polynomial factor. For a lift \(p(z)=\sum_{j=0}^d p_j z^j\), with \(p_d\neq0\) and no common finite zero, the lift at infinity is \(\zeta^d p(1/\zeta)\), which does not vanish at \(\zeta=0\). The homogeneous lift \(p^{\rm hom}(\xi_0,\xi_1)=\sum_{j=0}^d p_j\xi_0^{d-j}\xi_1^j\) represents the same curve. The degree is \(d\), the negative of the degree of the tautological line. In particular, a saturated Pl\"ucker lift \(p_F\) is nowhere zero in either local trivialization, and
\begin{equation}\label{eq:prelim-plucker-curvature}
 \mathcal D\log\|p_F(z)\|^2=\|A'_F\|_{\rm HS}^2,
 \qquad \frac1\pi\int_{\mathbb C}\mathcal D\log\|p_F\|^2\,dx\,dy=d.
\end{equation}
The integral follows from Green's formula and the asymptotics \(\log\|p_F(z)\|^2=2d\log|z|+O(1)\). This curvature is that of the saturated line, rather than the distributional curvature of a possibly vanishing derivative wedge.

For later degree arguments, the squared norm of a polynomial lift is regarded as a polynomial in independent variables \(z,w\), by replacing \(\bar z\) with \(w\):
\begin{equation}\label{eq:prelim-polarization}
 \|p(z)\|^2\longleftrightarrow \mathcal N(z,w)
   =\sum_{i,j=0}^d H(p_i,p_j)w^i z^j.
\end{equation}
The bidegree is \((d,d)\) because the coefficient of \(z^d w^d\) is \(\|p_d\|^2>0\). Equality on the real diagonal \(w=\bar z\) implies polynomial equality, since the substitution \(z=x+iy\), \(w=x-iy\) is an invertible complex linear change of variables. This elementary polarization principle is used in the round-norm factorization in Lemma~\ref{lem:many-round-norm-factors}; compare \cite{JieJiaoQuaternionic2026}.

\subsection{Projective Frenet sequences and standard spheres}\label{sec:prelim-frenet}
Let \(F_0:S^2\to\mathbb{CP}^d\) be a linearly full holomorphic curve, and take a local holomorphic lift \(f_0\). The index of a Frenet vector is not an ordinary derivative index. On the common regular set, the monic Frenet vectors \(f_j\) are obtained by Gram--Schmidt from \(f_0,\partial f_0,\ldots,\partial^d f_0\), with the coefficient of the highest derivative equal to one. The saturated lines \(F_j=\mathbb C f_j\) form the harmonic sequence, and the recursion and connection densities are
\[
 f_{j+1}=\partial f_j-(\partial\log\|f_j\|^2)f_j,
 \qquad \lambda_j=\frac{\|f_{j+1}\|^2}{\|f_j\|^2}.
\]
We set \(\lambda_{-1}=\lambda_d=0\). In local nowhere-zero induced-holomorphic frames \(e_j\) of the saturated lines, write \(A'_{F_j}e_j=\beta_j e_{j+1}\). The coefficient \(\beta_j\) is holomorphic and
\[
 \lambda_j=|\beta_j|^2\frac{\|e_{j+1}\|^2}{\|e_j\|^2}.
\]
Thus the arrow norm extends smoothly, even if a monic vector vanishes. The ramification divisor of the arrow is the zero divisor of the section of \(\operatorname{Hom}(F_j,F_{j+1})\otimes K_{S^2}\); if its total multiplicity is \(\nu_j\), then
\[
 \deg F_{j+1}-\deg F_j=2+\nu_j.
\]
For the osculating bundle \(\mathcal S_j=F_0\oplus\cdots\oplus F_j\), let \(\delta_j=-\deg\det\mathcal S_j\). The preceding identity gives \(\delta_{j+1}-2\delta_j+\delta_{j-1}=-2-\nu_j\), with \(\delta_{-1}=\delta_d=0\). The degree of the original curve need not be the dimension of its projective span. The Frenet equations, their metric formula, and the saturated norm identities are established in Lemma~\ref{lem:scalar-frenet-and-saturated-norms}; see also \cite{EellsWood1983,BoltonEtAl1988}.

For \(d\geq1\) the standard Veronese curve has seed
\[
 v_0^{(d)}(z)=(\sqrt{\tbinom d0},\sqrt{\tbinom d1}z,\ldots,z^d)^{\mathsf T}.
\]
Its Frenet lines are denoted by \(V_j^{(d)}\), \(0\leq j\leq d\). Each is a conformal harmonic sphere, and the standard connection densities and induced projective metrics are
\begin{equation}\label{eq:prelim-veronese}
 \lambda_j^{(d)}=\frac{(j+1)(d-j)}{(1+|z|^2)^2},\qquad
 g_{\rm FS}(V_j^{(d)})=[d+2j(d-j)]g_0.
\end{equation}
These classical models underlie the projective rigidity theorems of Bando--Ohnita and Bolton--Jensen--Rigoli--Woodward \cite{BandoOhnita1987,BoltonEtAl1988}. Rather than appeal to the classification of a single projective sphere, we will prove a simultaneous rigidity result in Proposition~\ref{prop:synchronized-projective-rigidity}, where only the sum of several component metrics is known to be round.

\subsection{The Hopf sphere and representation-theoretic notation}\label{sec:prelim-hopf}
We use the unit three-sphere \(S^3=\{\xi=(\xi_0,\xi_1)\in\mathbb C^2:\|\xi\|=1\}\), identified with \(SU(2)\) by
\[
 \xi\longmapsto
 \begin{pmatrix}\xi_0&-\bar\xi_1\\\xi_1&\bar\xi_0\end{pmatrix}.
\]
The Hopf map \(\pi:S^3\to\mathbb{CP}^1\), \(\xi\mapsto[\xi_0:\xi_1]\), has unit-speed circle fibers \(e^{it}\xi\); under the group identification they are orbits of right multiplication by the diagonal circle \(U(1)\subset SU(2)\). The vertical unit field is \(T(\xi)=i\xi\), and the horizontal space is \(\{v:H(\xi,v)=0\}\). With the round unit metric on \(S^3\), the Hopf map is a Riemannian submersion onto \((S^2,g_0)\) with geodesic fibers. In particular, pulling a harmonic map back by \(\pi\) gives a harmonic map \cite{BairdWood2003}. We distinguish this map from the twistor projection \(\pi_{\rm tw}\).

A vector-valued function \(u\) on \(S^3\) has Hopf weight \(q\in\mathbb Z\) if \(u(e^{it}\xi)=e^{iqt}u(\xi)\), or equivalently \(Tu=iqu\). A homogeneous holomorphic lift of degree \(d\) has weight \(d\); its conjugate has weight \(-d\). A unit lift of a line on the Hopf sphere may have nonzero weight even when there is no nowhere-zero section of the line on the base. The explicit horizontal fields \(Z,\bar Z\) and the degree filtration on the polynomial coordinate ring of \(S^3\) will be introduced in Lemma~\ref{lem:common-hopf-polynomial-algebra}.

For reference, the irreducible complex unitary representations of \(SU(2)\) are the symmetric powers \(\mathcal H_d=\operatorname{Sym}^d\mathbb C^2\), \(d\geq0\), with \(\dim_{\mathbb C}\mathcal H_d=d+1\). The orthonormal monomial basis \(e_0,\ldots,e_d\) has circle weights \(d-2j\). In the normalization of the Lie algebra operators used later, the weight and lowering operators satisfy
\[
 \mathsf H e_j=(d-2j)e_j,\qquad
 \mathsf E_-e_j=\sqrt{(j+1)(d-j)}\,e_{j+1},\qquad \mathsf E_+=\mathsf E_-^*.
\]
At the endpoints the absent terms are zero. In particular, \([\mathsf H,\mathsf E_\pm]=\pm2\mathsf E_\pm\) and \([\mathsf E_+,\mathsf E_-]=\mathsf H\). The antilinear extension of \((a,b)\mapsto(-\bar b,\bar a)\) to the symmetric power commutes with the group and squares to \((-1)^d I\). Thus the even symmetric powers have a compatible real form, and the odd symmetric powers have a compatible quaternionic structure. Standard representation-theoretic background can be found in \cite[Lecture~11]{FultonHarris1991}.  We reserve the symbol \(\mathsf H\) for the representation weight operator.

\subsection{Classical Bor\r{u}vka spheres}\label{sec:prelim-boruvka}
The real middle members of the even-degree Veronese sequences are the
classical full minimal two-spheres in unit Euclidean spheres; see
\cite{Boruvka1933,Calabi1967,BandoOhnita1987,BoltonEtAl1988}. We recall their standard
representation-theoretic description and fix the real-structure convention
used in the classification.

\begin{lemma}[Standard real and quaternionic structures]\label{lem:veronese-real-form}
In the standard orthonormal monomial basis \(e_0,\ldots,e_d\) of \(\mathcal H_d=\operatorname{Sym}^d\mathbb C^2\), define
\begin{equation}
T_d\!\left(\sum a_je_j\right)=\sum(-1)^j\bar a_je_{d-j}.
\label{eq:R25}
\end{equation}
This antiunitary map satisfies \(T_d^2=(-1)^dI\), commutes with the natural unitary representation \(\rho_d:SU(2)\to U(\mathcal H_d)\), and satisfies
\begin{equation}
V_j^{(d)}(g\cdot0)=\rho_d(g)\mathbb Ce_j,\qquad
T_dV_j^{(d)}=V_{d-j}^{(d)}.
\label{eq:R26}
\end{equation}
If \(d=2k\), its fixed real space \(\mathcal R_{2k}\) has real dimension \(2k+1\), and the middle line admits a smooth real unit lift
\begin{equation}
X_k(g\cdot0)=\rho_{2k}(g)i^ke_k\in S(\mathcal R_{2k}).
\label{eq:R27}
\end{equation}
The map \(X_k\) is a full conformal harmonic sphere with metric \(2k(k+1)g_0\), which we call the standard Bor\r{u}vka sphere.
\end{lemma}

\begin{proof}
The standard antiunitary map \((a,b)\mapsto(-\bar b,\bar a)\) commutes with the standard representation of \(SU(2)\). On its symmetric power, the map is precisely \eqref{eq:R25} in the normalized monomial basis. Applying it twice to the basis vectors gives \(T_d^2=(-1)^dI\). The Veronese seed is \((1,z)^{\otimes d}\), hence is \(SU(2)\)-equivariant. The Gauss transform commutes with holomorphic automorphisms of the domain and unitary isometries of the target, so all the Frenet lines are equivariant. At the base point zero the \(j\)-th line is \(\mathbb Ce_j\), giving \eqref{eq:R26}.

For \(d=2k\), \(T_d\) is an antiunitary involution. Every vector is a complex linear combination of two fixed real vectors, so its fixed real space has dimension \(2k+1\), and the Hermitian inner product restricts to a real Euclidean inner product. The vector \(i^ke_k\) is fixed by \(T_d\). The stabilizer of the base point is the diagonal circle, whose weight on \(e_j\) is \(d-2j\). The middle weight is zero, so \eqref{eq:R27} is independent of the choice of \(g\), yielding a unit lift on the entire sphere, rather than merely a local choice of sign.

The line \(V_k^{(2k)}\) is conformal and harmonic. Real projective space is the totally geodesic fixed-point submanifold of conjugation on complex projective space, and the unit sphere covers it by a local isometry for the present projection metric. Hence the real unit lift \(X_k\) is also conformal and harmonic. Its metric is \(2k(k+1)g_0\) by \eqref{eq:prelim-veronese}. The complexification of any constant real space containing its image contains its full Frenet chain, so that real space is all of \(\mathcal R_{2k}\).
\end{proof}

\subsection{Known homogeneous models}\label{sec:prelim-homogeneous-models}
We record the homogeneous models relevant to this paper, in the
normalizations of Subsection~\ref{sec:prelim-models}. The homogeneous
classifications for complex hyperquadrics and quaternionic projective
spaces are developed in \cite{PengWangXu2016,FeiHe2017,FeiPengXu2020}.
The constructions below fix our notation for these models; the subsequent
sections prove that the hypotheses of this paper force an arbitrary
immersion to have one of these forms. They also verify the Gauss sequences
and congruence statements needed here.

\paragraph{The conjugate and real types in quadrics.}
For \(m\geq2\), choose an isometric complex-linear embedding
\(U:\mathcal H_m\to V=\mathbb C^{2m+2}\) with
\(W=\operatorname{im}U\) and \(V=W\mathbin\perp\bar W\).
For \(1\leq\ell\leq m-1\), the conjugate-type model is
\[
 E=UV_\ell^{(m)}\oplus\overline{UV_\ell^{(m)}},
 \qquad K_Q=\frac{2}{m+2\ell(m-\ell)}.
\]
For the real type, take positive integers \(k,h\) with \(k+h=m\) and
orthogonal real blocks of dimensions \(2k+1\) and \(2h+1\).
With the standard Bor\r{u}vka spheres in these blocks, put
\[
 E=\mathbb CX_k\oplus\mathbb CX_h,\qquad
 K_Q=\frac{2}{k(k+1)+h(h+1)}.
\]
Both planes are invariant under conjugation. The first is oriented by
the local real and imaginary parts of a unit lift of \(UV_\ell^{(m)}\);
the second is oriented by \((X_k,X_h)\). They yield maps to \(Q_{2m}\).
The standard projective metric formula \eqref{eq:prelim-veronese} and
orthogonality of the two constant blocks give the displayed curvatures.
The diagonal \(SU(2)\)-actions on the blocks exhibit homogeneity.

In \cite[Theorem~5.4 and Remark~(1)]{PengWangXu2016}, the conjugate
type corresponds to the single-block endpoint of Type (I) for \(m\)
odd and of Type (II) for \(m\) even and \(m-2\ell\ne0\).
Their degree parameter is \(m\), and their weight is \(m-2\ell\)
(up to sign). When \(m=2\ell\), the model is Type (III.I).
The real type corresponds to Type (III.II) with even degrees \(2k,2h\)
if \(k\ne h\), and to Type (III.I) if \(k=h\). These identifications
also follow by taking the real forms of the indicated weight vectors.
Their induced projective curvature is \(K_{\rm PWX}=2K_Q\). To compare the denominators, note that for the conjugate type the projective denominator satisfies
\[
 m^2+2m-(m-2\ell)^2=2[m+2\ell(m-\ell)],
\]
and for the real type it is
\( (2k)^2+(2h)^2+2(2k+2h)=4[k(k+1)+h(h+1)]\).
This uses the metric comparison of Subsection~\ref{sec:prelim-models}.

\paragraph{The split type in quaternionic projective space.}
Choose a complex-linear isometric embedding \(U:\mathcal H_n\to V\)
such that \(V=W\mathbin\perp JW\) with \(W=\operatorname{im}U\).
For \(1\leq\ell\leq n-1\), the model is
\[
 E=UV_\ell^{(n)}\oplus JUV_\ell^{(n)},\qquad
 K_{\mathbb H}=\frac{4}{n+2\ell(n-\ell)}.
\]
The representation on \(W\), together with its \(J\)-conjugate on \(JW\),
makes this a homogeneous quaternionic sphere. Its metric follows by adding
the two equal projective contributions and applying \eqref{eq:prelim-quaternionic-metric}.
This is the family in \cite[Theorem~5.5(2) and Remark~5.6(b)]{FeiHe2017},
with \(p=\ell\) or \(p=n-\ell\). Its image is contained in a totally
geodesic copy of \(\mathbb{CP}^n\) in \(\mathbb{HP}^n\); it is
quaternionically linearly full even though it is not proper in the
sense of avoiding all proper totally geodesic submanifolds. The
Grassmannian curvature given there is \(2/[n+2\ell(n-\ell)]\).

\paragraph{The mixed quaternionic models.}
The constructions involving two distinct odd-degree irreducible
representations are due to Fei, Peng, and Xu
\cite[Proposition~4.3 and Theorem~4.4(4)--(5), arXiv:1806.08483v1]{FeiPengXu2020}.
We use a weight-basis realization in which the relative signs are
incorporated into the antiunitary structure, rather than into the
coefficients of the base vector.

\begin{definition}[Two-summand mixed model]\label{def:explicit-double-model}
For \(k\geq1\) let \(\mathcal H_{2k-1}=\operatorname{Sym}^{2k-1}\mathbb C^2\) with orthonormal weight basis \(e_0^{(k)},\ldots,e_{2k-1}^{(k)}\), and define
\begin{equation}
\mathsf H e_j^{(k)}=(2k-1-2j)e_j^{(k)},\quad
\mathsf E_-e_j^{(k)}=\sqrt{(j+1)(2k-1-j)}e_{j+1}^{(k)},\quad \mathsf E_+=\mathsf E_-^*.
\label{eq:H44}
\end{equation}
For positive \(a<b\), on \(\mathcal H_{2a-1}\oplus \mathcal H_{2b-1}\) set
\begin{equation}
Je_j^{(k)}=\epsilon_k(-1)^{j+k-1}e_{2k-1-j}^{(k)},
\qquad \epsilon_a=-1,\quad\epsilon_b=1,
\label{eq:H45}
\end{equation}
extended antilinearly. This is antiunitary, squares to \(-I\), and commutes with the \(SU(2)\) representation. Set
\begin{equation}
x_a=e_{a-1}^{(a)},\quad x_b=e_{b-1}^{(b)},\quad
x=\sqrt{a/(a+b)}\,x_a+\sqrt{b/(a+b)}\,x_b,\quad y=Jx.
\label{eq:H46}
\end{equation}
The model is \(E_{a,b}(gU(1))=\rho(g)\operatorname{span}\{x,y\}\). In these coordinates \(\mathsf E_+Jx_a=-a x_a\) and \(\mathsf E_+Jx_b=b x_b\). Formula \eqref{eq:H45} fixes the relative phase explicitly. A constant unitary identification of this quaternionic space with a prescribed standard \((V,J)\) gives the same model there.
\end{definition}

In the notation of \cite{FeiPengXu2020}, the quaternionic dimensions
are \(m_1=a,m_2=b\). Their real or purely imaginary relative mixing
coefficient, according to the parity of \(a+b\), is encoded by
\eqref{eq:H45}: multiplying a weight vector by \(i\) reverses the
sign in its antilinear weight-one relation. The two descriptions
therefore have the same mixing norms and opposite signed
weight-one contributions. For the parameter range used in this
paper, \(a+b=n+1\) and \(b-a\geq2\), these are homogeneous minimal
two-spheres of curvature
\[
 K_{\mathbb H}=\frac{4}{a^2+b^2-1}.
\]
The explicit Gauss-arrow calculation in the nonsplit classification will
also verify the stated metric, strong isotropy, irreducibility, and
geometric nonsplitting for this range.

\section{Common geometric and algebraic tools}\label{sec:common}
\subsection{Unified conventions and saturated Gauss flags}

\paragraph{Standing assumptions.}
In Sections~\ref{sec:common}--\ref{sec:classification}, unless stated
otherwise, the immersions satisfy the linear fullness, irreducibility,
strong isotropy, conformality, minimality, and constant-curvature
hypotheses of Theorem~\ref{thm:unified-irreducible-classification}.

\begin{definition}[Geometric splitting]\label{def:geometric-splitting}
The full harmonic sequence is \emph{geometrically split} if it admits
an orthogonal decomposition into rank-one chains compatible with the
induced Hermitian connections and all forward and backward Gauss
arrows. This is distinct from an abstract holomorphic splitting or a
direct-sum decomposition of the ambient representation.
\end{definition}

Write \(\sigma=C\) in the real case and \(\sigma=J\) in the quaternionic
case. We write the ambient complex dimension as \(2r+2\) once the full
flag establishes its evenness: \(r=n/2\) for quadrics and \(r=n\) for
quaternionic projective spaces. This \(r\) is not the isotropy order
\(r_{\rm iso}\). Smooth identities on the regular set extend across
isolated rank drops by continuity.

The orthogonality principle for iterated Gauss bundles is classical
(see \cite[Lemmas~3.1--3.2]{BurstallWood1986}); the following formulation
records the additional fixed-locus symmetry, fullness, and quotient
connection needed in our setting.

\begin{lemma}[The saturated full Gauss flag]\label{lem:common-gauss-flag}
In either case there exists a finite orthogonal full flag
\begin{equation}
V=\bigoplus_{j=-s}^{s}E_j,
\qquad \sigma E_j=E_{-j},\qquad \operatorname{rank}E_0=2,
\label{eq:C1}
\end{equation}
such that
\begin{equation}
\partial E_j\subset E_j\oplus E_{j+1},\qquad
\bar\partial E_j\subset E_{j-1}\oplus E_j.
\label{eq:C2}
\end{equation}
The ranks of the forward half-sequence are nonincreasing. Let \(F=\bigoplus_{j<0}E_j\). Then \(F\) is an ambient holomorphic isotropic subbundle of rank \(r\), and
\begin{equation}
V=F\mathbin\perp E\mathbin\perp\sigma F,\quad
F^{\perp_{B_\sigma}}=F\oplus E,\quad
\mathcal E=F^{\perp_{B_\sigma}}/F\simeq E.
\label{eq:C3}
\end{equation}
The last isometric identification preserves the quotient holomorphic structure, the Chern connection, and the metric. In particular, in the real case the ambient complex dimension is \(2m+2\), so \(n=2m\); henceforth we set \(r=m\) in that case.
\end{lemma}

\begin{proof}
The real and quaternionic Grassmannians are fixed-point components of the antiholomorphic isometric involution \(U\mapsto\sigma U\) on the complex Grassmannian, and are therefore totally geodesic. Thus their conformal minimal maps correspond to harmonic maps into the complex Grassmannian. If the second fundamental form is \(A\,dz+C\,d\bar z\), the off-diagonal flatness equation and the harmonic map equation are, respectively, \(D_{\bar z}A-D_zC=0\) and \(D_{\bar z}A+D_zC=0\). It follows that \(A\) is a holomorphic homomorphism with respect to the induced structures.

We record the Gauss transform calculation used here. On the regular set put \(U_+=\operatorname{im}A\) and \(R=(U\oplus U_+)^\perp\). Holomorphicity gives \(\bar\partial U_+\subset U\oplus U_+\), so the \((1,0)\)-part of the ambient connection relative to \((U,U_+,R)\) has the form
\[
\begin{pmatrix}D_z^U&B_0&C_0\\ A&D_z^{U_+}&0\\0&T_0&D_z^R\end{pmatrix}.
\]
The off-diagonal blocks of its \((0,1)\)-part are the negative adjoints. The backward image is the image of \(-A^*\), contained in \(U\). The corresponding blocks of the flatness equation give \(D_{\bar z}B_0=0\) and \(D_{\bar z}T_0-C_0^*B_0=0\), which are precisely the holomorphicity equations for \(A'_{U_+}=(B_0,T_0)\): the induced \((0,1)\)-connection on \(U\oplus R\) has off-diagonal block \(-C_0^*\) from \(U\) to \(R\), and zero block from \(R\) to \(U\), so its contribution is exactly \(-C_0^*B_0\). Hence the Gauss transform remains harmonic, \(G''G'(U)\subset U\), and the analogous assertion holds in the reverse direction. The image inclusions yield \eqref{eq:C2} on the regular set. For instance, \((I-P_j-P_{j+1})\partial|_{E_j}\) is a smooth bundle homomorphism, since the coefficient derivative of a section is annihilated by the prefactor. Its vanishing extends by continuity to rank-drop points; the backward identity is analogous. The ranks are nonincreasing in each outward direction. Antiunitarity gives \(\partial(\sigma u)=\sigma\bar\partial u\), and consequently \(\sigma E_j=E_{-j}\).

Strong isotropy first gives \(E_0\perp E_j\) for every \(j\ne0\). Suppose \(E_{i-1}\perp E_j\) for \(j>i-1\). Choose local sections \(u\in E_{i-1}\) and \(v\in E_j\), with \(j>i\). Differentiating the orthogonality relation gives
\(0=\bar\partial H(u,v)=H(\partial u,v)+H(u,\bar\partial v)\). The second term vanishes by \eqref{eq:C2}, and only the pairing with the forward image remains in the first term. Thus \(E_i\perp E_j\). Induction proves orthogonality of the positive half-chain, and the negative half-chain follows by applying \(\sigma\). For the mixed pairs, assume that \(E_i\perp E_k\) for every \(k<0\), starting with \(i=0\). Take local sections \(u\in E_i\), \(v\in E_k\). Since \(\bar\partial v\in E_{k-1}\oplus E_k\), the term \(H(u,\bar\partial v)\) vanishes. Differentiating \(H(u,v)=0\) gives \(H(\partial u,v)=0\). The \(E_i\)-component of \(\partial u\) is already orthogonal to \(E_k\), and its remaining component ranges over the forward image on the regular set. Hence \(E_{i+1}\perp E_k\) for every \(k<0\), completing the induction. Continuity handles isolated zeros.

Only finitely many nonzero mutually orthogonal layers can occur in the finite-dimensional ambient space. By \eqref{eq:C2}, their sum is closed under differentiation in both directions and is therefore a constant subspace. It is \(\sigma\)-invariant and contains \(E\), so linear fullness forces it to be \(V\). Consequently \(\dim V=2+2\sum_{j>0}\operatorname{rank}E_j=2r+2\).

Equation \eqref{eq:C2} gives \(\bar\partial F\subset F\) and \(\partial F\subset F\oplus E\). Orthogonality implies \(B_\sigma(F,F)=B_\sigma(F,\partial F)=0\), and a dimension count gives \eqref{eq:C3}. Projection onto \(E\) identifies the quotient \(\bar\partial\)-operator with \(P_E\bar\partial\) and the quotient metric with the ambient metric restricted to \(E\). Hence the Chern connections also agree.
\end{proof}

\begin{lemma}[Curvature equations and propagation of splitting]\label{lem:common-curvature-and-propagation}
Let \(A_j=A'_{E_j}:E_j\to E_{j+1}\). With the curvature convention \((\partial_{\bar z},\partial_z)\), the diagonal flatness equations for the full flag read
\begin{equation}
R_j=A_j^*A_j-A_{j-1}A_{j-1}^*.
\label{eq:C6}
\end{equation}
Write \(\mathcal G_+=(A'_E)^*A'_E\) in either geometry.
\begin{enumerate}
\item If \(E=L\oplus M\) is a parallel orthogonal splitting and \(\mathcal G_+\) preserves both lines, the splitting propagates along every arrow to a geometric splitting into two chains with mutually orthogonal constant spanning spaces.
\item In either geometry, a sufficient condition for the criterion in (1) is that the two parallel central lines are harmonic as projective maps.
\item In the quaternionic case, putting \(\mathcal G_-=J\mathcal G_+J^{-1}\), one has
\begin{equation}
\mathcal G_++\mathcal G_-=(\operatorname{tr}\mathcal G_+)I,
\label{eq:C4}
\end{equation}
\begin{equation}
R_E=\mathcal G_+-\mathcal G_-=2\mathcal G_+-(\operatorname{tr}\mathcal G_+)I.
\label{eq:C5}
\end{equation}
\item In the quaternionic case, the existence of a parallel complex line in the central connection is equivalent to geometric splitting.
\end{enumerate}
\end{lemma}

\begin{proof}
In a frame adapted to the full flag, the off-diagonal blocks of the ambient connection are the adjacent blocks \(A_jdz\) and \(-A_j^*d\bar z\). Taking the diagonal blocks of the flatness equation gives \eqref{eq:C6}.

\emph{(1).} At a layer with a parallel splitting for which \(A_j^*A_j\) is diagonal, the two nonzero image lines are orthogonal. Since \(A_j\) is holomorphic, their saturated images are holomorphic lines of the next layer. Orthogonal complementary holomorphic lines are preserved by the Chern connection. The curvature of the next layer and \(A_jA_j^*\) are both diagonal, so \eqref{eq:C6} makes \(A_{j+1}^*A_{j+1}\) diagonal. At the center the same equation makes \(A_{-1}A_{-1}^*\) diagonal. The backward arrows are holomorphic for the conjugate complex structure, so the analogous induction applies in the reverse direction.

If the generic rank drops to one, two nonzero orthogonal image lines cannot coexist. Each restricted holomorphic line-bundle arrow is either identically zero or nonzero off a discrete set. Consequently precisely one restricted arrow vanishes identically, and its branch terminates globally. The rank cannot subsequently increase. Isolated zeros of the arrows are handled by saturation and continuity. Each branch has derivatives involving only its preceding, current, and succeeding terms. The induced connections preserve the branch lines, so the restriction of each holomorphic Gauss arrow to a branch is again holomorphic as a homomorphism between the induced line bundles. The induced connection on the succeeding line is the restriction of the connection on the orthogonal complement of the current line, by the backward band relation. Thus the projective forward second fundamental form is holomorphic, which is the projective harmonicity equation. This remains true at isolated zeros by smoothness. The finite sum of each branch is closed under ambient differentiation, hence is a constant subspace. The two branches are orthogonal and, by \eqref{eq:C1}, span \(V\).

\emph{(2).} Suppose both parallel central lines are harmonic. Take unit sections \(s,t\) of the two lines and put \(u=A'_Es\). Harmonicity of the projective line implies that \(\bar\partial u\) has no component along \(t\). Differentiating orthogonality gives \(H(t,\bar\partial u)=-H(A'_Et,A'_Es)\). Thus the two forward images are orthogonal, or equivalently \(\mathcal G_+\) is diagonal.

\emph{(3).} Quaternionic compatibility gives \(\mathcal G_-=J\mathcal G_+J^{-1}\). Writing an arbitrary two-by-two Hermitian matrix in an orthonormal basis \((u,Ju)\) gives \eqref{eq:C4}; equation \eqref{eq:C5} follows from \eqref{eq:C6}.

\emph{(4).} In the quaternionic case, the complement of a parallel line \(L\) is \(JL\), also parallel. The projection onto \(L\) commutes with \(R_E\), and \eqref{eq:C5} implies that it commutes with \(\mathcal G_+\). Hence (1) applies. Conversely, a geometric splitting gives a parallel line at the center.
\end{proof}

\subsection{Constant curvature and round Pl\"ucker norms}

\begin{lemma}[Factorization of round norms]\label{lem:many-round-norm-factors}
Let \(p_\alpha(z)\) be finitely many primitive vector polynomials of degrees \(d_\alpha\), and set \(\mathcal N_\alpha=\|p_\alpha\|^2>0\). If
\[
\mathcal D\log\prod_\alpha \mathcal N_\alpha=A(1+|z|^2)^{-2},
\]
then \(A=\sum_\alpha d_\alpha\) and
\begin{equation}
\mathcal N_\alpha=C_\alpha(1+|z|^2)^{d_\alpha},\qquad C_\alpha>0.
\label{eq:C14}
\end{equation}
Constant and repeated factors are allowed.
\end{lemma}

\begin{proof}
At infinity, \(\log \mathcal N_\alpha=2d_\alpha\log|z|+O(1)\). Green's formula and \(\int_{\mathbb C}(1+|z|^2)^{-2}dxdy=\pi\) give the stated sum of degrees. Using the saturated lift \(\zeta^{d_\alpha}p_\alpha(1/\zeta)\) at infinity, we see that \(\log[\prod \mathcal N_\alpha/(1+|z|^2)^A]\) is a smooth harmonic function on the sphere, hence constant. Polarizing \(\bar z\) to an independent variable \(w\) yields \(\prod \mathcal N_\alpha(z,w)=C(1+zw)^A\). Since \(1+zw\) is irreducible in \(\mathbb C[z,w]\), unique factorization makes every factor a constant multiple of a power of \(1+zw\). The nonzero squared norm of the leading vector coefficient ensures bidegree \((d_\alpha,d_\alpha)\), so the exponent is exactly \(d_\alpha\). Positivity on the real diagonal implies that the constants are positive.
\end{proof}

\begin{lemma}[Round Pl\"ucker norms and polynomial projections]\label{lem:common-round-plucker}
There exist a common spherical coordinate and a positive integer \(D\) such that
\begin{equation}
g_G(E)=2Dg_0,\quad K_G=2/D,\quad K_{\mathbb H}=4/D
\quad\text{(the last only in the quaternionic case)}.
\label{eq:C7}
\end{equation}
The saturated homogeneous Pl\"ucker lift of \(F\) can be normalized to satisfy
\begin{equation}
\|p_F(\xi_0,\xi_1)\|^2=(|\xi_0|^2+|\xi_1|^2)^D.
\label{eq:C8}
\end{equation}
In particular, on the Hopf sphere the pullback of the central projection \(P\) is polynomial in the four real coordinates.
\end{lemma}

\begin{proof}
The coordinate ratios of a saturated holomorphic sphere are rational functions. Clearing denominators and removing common factors yields a primitive polynomial Pl\"ucker vector with no common zeros. Homogenization using the actual degree gives a nonvanishing lift at infinity as well. Differentiating the Gram determinant of a local full-rank holomorphic frame gives the determinant curvature formula. The sole boundary arrow of \(F\) is \(E_{-1}\to E\), the negative adjoint of \(A''_E\); antiunitarity makes the trace norms of the forward and backward forms equal. Therefore
\begin{equation}
\mathcal D\log\|p_F(z)\|^2=\operatorname{tr}((A'_E)^*A'_E),
\qquad g_G(E)=2\mathcal D\log\|p_F(z)\|^2|dz|^2.
\label{eq:C9}
\end{equation}
By Gauss--Bonnet, a constant-curvature immersion of the sphere has positive curvature. A single conformal choice of coordinate therefore puts its metric in the form of a constant multiple of \(g_0\). Green's formula identifies that constant as \(2D\), where \(D\) is the degree of the primitive lift. The single-factor case of Lemma~\ref{lem:many-round-norm-factors} gives \eqref{eq:C8}. Throughout, curvature is computed on the saturated flag, without discarding any ramification divisor.

On \(S^3\), \(p_F\) is a unit decomposable exterior vector. Contraction with it and its adjoint gives the entries of \(P_F\), all of which are polynomial. By \eqref{eq:C3}, \(P=I-P_F-P_{\sigma F}\) is polynomial as well.
\end{proof}

\subsection{Polynomial algebra and harmonic equations on the Hopf sphere}

\begin{lemma}[Degree filtration and rank-one projections]\label{lem:common-hopf-polynomial-algebra}
On the unit sphere \(S^3\subset\mathbb C^2\), define
\[
T=i\sum_{\alpha=0}^1(\xi_\alpha\partial_{\xi_\alpha}-\bar\xi_\alpha\partial_{\bar\xi_\alpha}),\quad
Z=-\bar\xi_1\partial_{\xi_0}+\bar\xi_0\partial_{\xi_1},\quad \bar Z=\overline Z,
\]
and set \(X=Z+\bar Z\), \(Y=i(\bar Z-Z)\). These fields form a real orthonormal left-invariant frame on the unit sphere. The Laplacian is \(\Delta_3=X^2+Y^2+T^2\), and
\begin{equation}
[\bar Z,Z]=iT,\quad[T,Z]=-2iZ,\quad[X,Y]=2T,\quad[T,X]=2Y,\quad[T,Y]=-2X.
\label{eq:C10}
\end{equation}
The Hopf horizontal metric is \(g_0\). Filter the ring and its fraction field
\[
\mathscr A=\mathbb C[x_1,x_2,x_3,x_4]/(\sum x_\alpha^2-1),\qquad
\mathscr K=\operatorname{Frac}\mathscr A
\]
by the minimum degree of polynomial representatives, assigning to a nonzero fraction the difference between the degrees of its numerator and denominator, and setting \(\deg 0=-\infty\). Then
\begin{equation}
\deg(fg)=\deg f+\deg g,\quad\deg f^*=\deg f,\quad
\deg(\mathcal X f)\leq\deg f\ (\mathcal X=X,Y,T,Z,\bar Z,\Delta_3).
\label{eq:C11}
\end{equation}
Degrees are also strictly additive when a vector is multiplied by a nonzero scalar. The ring \(\mathscr A\) is a unique factorization domain whose only units are nonzero constants, and each polynomial Hermitian projection \(\Pi\) of rank one admits a factorization
\begin{equation}
\Pi=uu^*,\qquad u^*u=1,\qquad u\in\mathscr A^N.
\label{eq:C12}
\end{equation}
\end{lemma}

\begin{proof}
The relations \eqref{eq:C10} follow by applying the fields to coordinate functions, and \(|Z(\xi_1/\xi_0)|=1+|z|^2\) verifies the Hopf metric. The vector fields have linear coefficients and do not increase degree; the same is true of their sum of squares \(\Delta_3\).

The vanishing ideal of the real sphere is precisely \((\sum x_\alpha^2-1)\). Dividing a polynomial by the relation \(x_4^2=1-x_1^2-x_2^2-x_3^2\) gives a remainder \(a(x_1,x_2,x_3)x_4+b(x_1,x_2,x_3)\). Vanishing at the two roots above the real open ball forces \(a=b=0\). The associated graded ring is
\begin{equation}
\operatorname{gr}\mathscr A=\mathbb C[x_1,x_2,x_3,x_4]/(\sum x_\alpha^2).
\label{eq:C13}
\end{equation}
A nondegenerate quadratic form in four variables is irreducible over \(\mathbb C\), so this ring is an integral domain. Nonvanishing of the product of leading terms yields additivity of degrees, the assertion about units, and well-defined degrees of fractions. Conjugation preserves the filtration, and the quotient rule yields the degree bound for derivatives of fractions. Matrix products, by contrast, satisfy only an upper bound on degree, not strict additivity.

A linear change of variables identifies \(\mathscr A\) with \(\mathbb C[a,b,c,d]/(ad-bc-1)\). The element \(a\) is prime, since the quotient modulo \(a\) is \(\mathbb C[b,b^{-1},d]\), and localization at \(a\) gives the UFD \(\mathbb C[a,a^{-1},b,c]\). For a prime element of the localization, clear powers of \(a\) and divide out any remaining powers of \(a\) to obtain a lift \(q\) not divisible by \(a\); this process terminates because each division by the nonunit \(a\) strictly enlarges the principal ideal, and \(\mathscr A\) is Noetherian. If \(af=qg\), primality of \(a\) gives \(g=ag_1\), hence \(f=qg_1\). Thus \((q)\) is saturated with respect to \(a\), and primality in the localization implies primality in the original ring. The units of \(\mathscr A[a^{-1}]\cong\mathbb C[a,a^{-1},b,c]\) are precisely \(\gamma a^k\), \(\gamma\in\mathbb C^\times\), \(k\in\mathbb Z\). Factorizations in the localization therefore lift to prime factorizations in the original ring: a negative exponent of \(a\) would force a product of primes not divisible by \(a\) to be divisible by \(a\), a contradiction. The original ring is consequently a UFD.

For a rank-one polynomial Hermitian projection \(\Pi\), all its
two-by-two minors vanish and \(\operatorname{tr}\Pi=1\) on the real
sphere. By the vanishing-ideal assertion these are identities in
\(\mathscr A\); thus \(\Pi\) has rank one over the fraction field.
Choose a primitive column vector \(v\) generating its image over that field, so its entries have no common prime divisor. If \(fv\) is a polynomial column, any prime in the denominator of the reduced fraction \(f\) would have to divide every entry of \(v\), a contradiction. Every polynomial image column is thus a polynomial multiple of \(v\), so \(\Pi=vs\) with \(sv=1\). Hermitian symmetry gives \(s=v^*/h\), where \(h=v^*v\). Since \(h\) divides every entry of the primitive column \(v^*\), it must be a unit, hence a nonzero constant. On the real sphere \(h>0\), and rescaling yields \eqref{eq:C12}.

In what follows we use only the integral-domain property and degree estimates for \eqref{eq:C13}. The involution on its complex null cone is not positive definite.
\end{proof}

\begin{remark}[Alternative proof of factoriality]\label{rem:nagata-factoriality}
Alternatively, factoriality follows from Nagata's criterion
\cite[Lemma~10.120.7]{StacksNagata}, since \(a\) is prime in the
Noetherian domain \(\mathscr A\) and \(\mathscr A[a^{-1}]\) is factorial.
\end{remark}

\begin{lemma}[Harmonic frame identity]\label{lem:common-harmonic-frame-identity}
The pullback of a harmonic projection to the Hopf sphere satisfies \([P,\Delta_3P]=0\). For any local unitary frame \(U\) with \(U^*U=I\) and \(PU=U\), put \(\Gamma_{\mathcal X}=U^*\mathcal X U\) and \(N_{\mathcal X}=(I-P)\mathcal X U\), where \(\mathcal X=X,Y,T\). Then
\[
(I-P)\Delta_3U=2\sum_{\mathcal X}N_{\mathcal X}\Gamma_{\mathcal X},
\]
\begin{equation}
\Delta_3U=2\sum_{\mathcal X}(\mathcal X U)\Gamma_{\mathcal X}+
U\left(\sum_{\mathcal X}\mathcal X\Gamma_{\mathcal X}-\sum_{\mathcal X}\Gamma_{\mathcal X}^2-\sum_{\mathcal X}N_{\mathcal X}^*N_{\mathcal X}\right).
\label{eq:C15}
\end{equation}
\end{lemma}

\begin{proof}
Harmonicity in dimension two is conformally invariant. The Hopf map is a Riemannian submersion onto \((S^2,g_0)\) with geodesic fibers; tracing the tension field in the horizontal and vertical directions therefore shows that the pullback is harmonic. Differentiate \(PU=U\) twice and project to the normal bundle. Since \(\mathcal X P\) interchanges the central and normal spaces and \((I-P)(\Delta_3P)P=0\), this gives the first identity. Moreover, \(\Gamma_{\mathcal X}\) is skew-Hermitian for real fields. Differentiating \(\Gamma_{\mathcal X}=U^*\mathcal X U\) gives \(U^*\Delta_3U=\sum_{\mathcal X}\mathcal X\Gamma_{\mathcal X}+\sum_{\mathcal X}\Gamma_{\mathcal X}^2-\sum_{\mathcal X}N_{\mathcal X}^*N_{\mathcal X}\). Combining the normal and central components and substituting \(N_{\mathcal X}=\mathcal X U-U\Gamma_{\mathcal X}\) yields \eqref{eq:C15}.
\end{proof}

\section{Common projective rigidity of split chains}\label{sec:projective}

\begin{lemma}[Full holomorphic seeds of split chains]\label{lem:two-full-holomorphic-seeds}
For a full chain in either case admitting the geometric splitting of Lemma~\ref{lem:common-curvature-and-propagation}, reindex each branch starting at its leftmost term to obtain
\[
F^{\alpha}_0,\ldots,F^{\alpha}_{d_\alpha}\subset W_\alpha,
\qquad \dim_{\mathbb C}W_\alpha=d_\alpha+1\quad(\alpha=1,2).
\]
The line \(F^{\alpha}_0\) defines a full holomorphic curve, and its successors are the saturated Frenet lines. The two central lines are \(F^1_{p_1},F^2_{p_2}\), where \(1\leq p_\alpha\leq d_\alpha-1\). All sequences use the same original complex structure and coordinate on the domain.
\end{lemma}

\begin{proof}
The first term of a finite branch has no backward arrow, so its \(\bar\partial\)-derivative lies in the line itself, making it an ambient holomorphic subbundle. Each succeeding term is the saturated forward image of its predecessor; hence these lines constitute the Frenet sequence of the holomorphic seed. Distinct terms are orthogonal and their sum is the constant spanning space of the branch, so their number equals its dimension. Any constant complex subspace containing the seed or the central line contains the entire chain generated by forward and backward differentiation. Thus both the seed and the central line are full in \(W_\alpha\).

Irreducibility makes the forward arrows from both central lines nonzero. The antiunitary structure gives rank two for the backward arrow as well, so both branches have nonzero terms before and after their central lines. This gives the asserted interior indices. No reparametrization of the domain is made in this argument.
\end{proof}

\begin{lemma}[Scalar Frenet equations and saturated norms]\label{lem:scalar-frenet-and-saturated-norms}
Let \(F_0:S^2\to\mathbb{CP}^d\) be a full holomorphic curve. On the regular set apply Gram--Schmidt orthogonalization with leading coefficient one to its successive derivatives. Write \(f_j\) for the resulting orthogonal vectors, \(h_j=H(f_j,f_j)\), \(\lambda_j=h_{j+1}/h_j\), and set \(\lambda_{-1}=\lambda_d=0\). These ratios are the squared norms of the saturated line arrows and extend smoothly by this geometric interpretation. Identities involving derivatives of their logarithms are initially used only on the regular set where the ratios are nonzero. Then
\begin{equation}
\begin{aligned}
\partial f_j&=f_{j+1}+(\partial\log h_j)f_j,&
\bar\partial f_j&=-\lambda_{j-1}f_{j-1},\\
\mathcal D\log h_j&=\lambda_j-\lambda_{j-1},&
\mathcal D\log\lambda_j&=\lambda_{j+1}-2\lambda_j+\lambda_{j-1}.
\end{aligned}
\label{eq:P19}
\end{equation}
Every Frenet line is conformal and harmonic, with metric
\begin{equation}
g_{\mathrm{FS}}(F_j)=(\lambda_{j-1}+\lambda_j)|dz|^2.
\label{eq:P20}
\end{equation}
There are primitive polynomial lifts \(p_j\) of degree \(\delta_j\) of the saturated osculating Pl\"ucker lines, whose positive squared norms \(\mathcal N_j=\|p_j\|^2\) satisfy
\begin{equation}
\mathcal D\log \mathcal N_j=\lambda_j,\qquad
\int_{\mathbb C}\lambda_j\,dx\,dy=\pi\delta_j.
\label{eq:P21}
\end{equation}
At the endpoints we set \(\mathcal N_{-1}=\mathcal N_d=1\) and \(\delta_{-1}=\delta_d=0\).
\end{lemma}

\begin{proof}
Since the coordinate ratios of a holomorphic sphere are rational, clearing denominators and removing common factors gives a polynomial seed \(f_0\) with no common finite zeros. Applying Gram--Schmidt to \(f_0,\partial f_0,\ldots\) preserves the leading derivative coefficient one. If the process terminated generically before the \(d\)-th term, the sum of the existing lines would be closed under ambient differentiation, contradicting fullness. The triangularity of forward differentiation gives the first identity in \eqref{eq:P19}. Differentiating the orthogonality relations shows that the backward derivative has only the preceding component, with coefficient \(-h_j/h_{j-1}\), yielding the second identity. Comparing the \(f_j\)-components of the mixed partial derivatives gives the third identity, and taking successive differences yields the Toda equation. Nonexistent vectors at the endpoints are omitted.

The two normal components lie in the mutually orthogonal lines \(F_{j-1}\) and \(F_{j+1}\); hence the Hopf differential vanishes. The second fundamental form is holomorphic, so the line is harmonic. The projection trace formula gives \eqref{eq:P20}, with normalization \(g_0\) on \(\mathbb{CP}^1\).

Set
\[
q_j=f_0\wedge\partial f_0\wedge\cdots\wedge\partial^j f_0
=f_0\wedge\cdots\wedge f_j.
\]
Remove the greatest common factor \(\sigma_j\) of the polynomial coordinates and put \(p_j=q_j/\sigma_j\). This vector has no common finite zeros. If its degree is \(\delta_j\), the lift \(\zeta^{\delta_j}p_j(1/\zeta)\) is also nonzero at \(\zeta=0\). Thus it defines a globally saturated lift, with \(\mathcal N_j>0\). The factor \(\sigma_j\) need not be constant; we will not take distributional derivatives of the logarithm of the norm of the possibly vanishing vector \(q_j\).

We prove \eqref{eq:P21} directly on the saturated holomorphic flag \(\mathcal S_j\). On the regular set it is \(F_0\oplus\cdots\oplus F_j\), and it is defined globally by the nowhere-vanishing decomposable Pl\"ucker vector \(p_j\). Decomposability extends from the regular set by the polynomial Pl\"ucker relations. Near any point choose a holomorphic matrix frame \(\mathbf s\) of full column rank, with Gram matrix \(G=\mathbf s^*\mathbf s>0\). Differentiation of \(\log\det G\) gives the everywhere smooth identity
\begin{equation}
\mathcal D\log\det G
=\operatorname{tr}\!\left(G^{-1}(\partial\mathbf s)^*(I-P_{\mathcal S_j})(\partial\mathbf s)\right)
=\|A'_{\mathcal S_j}\|_{\mathrm{HS}}^2.
\label{eq:P21a}
\end{equation}
The ratio of the local nonvanishing wedge frame \(\det\mathbf s\) to \(p_j\) is a nowhere-vanishing holomorphic function, so the logarithms of their squared norms have the same smooth \(\mathcal D\)-derivative, with no divisor term. On the regular set the banded Frenet equations show that the only block of \(A'_{\mathcal S_j}\) is \(F_j\to F_{j+1}\), whose squared norm is \(\lambda_j\). Both sides are smooth quantities on the saturated bundles, so equality holds at all ramification points. Thus \eqref{eq:P21} is a direct curvature formula for the saturated flag and does not require \(\sigma_j\) to be constant.

To distinguish the normalizations, consider the original identity \(\|q_j\|^2=|\sigma_j|^2\mathcal N_j\). The equality \(\mathcal D\log|\sigma_j|^2=0\) holds only on the open set where \(\sigma_j\ne0\). Taking the distributional derivative of the original \(\log\|q_j\|^2\) at the zeros produces the same divisor masses; the distributional curvature of the singular logarithm must not be identified with the smooth \(\lambda_j\). Formula \eqref{eq:P21a} uses full-rank saturated frames throughout, avoiding both distributional terms.

For example, for \(f_0=(1,z^2,z^3)\) the first wedge product has a common factor \(z\). Putting \(t=|z|^2\), the saturated squared norm is \(\mathcal N_1=4+9t+t^3\), and the smooth extension of the Frenet ratio gives
\begin{equation}
\lambda_1=\frac{36(1+t^2+t^3)}{(4+9t+t^3)^2}
=\mathcal D\log \mathcal N_1,\qquad \lambda_1(0)=\frac94.
\label{eq:P21b}
\end{equation}
Thus a nonconstant common factor does not invalidate the smooth curvature formula for the saturated flag; ramification is genuinely allowed here.

Finally, \(\log \mathcal N_j=2\delta_j\log|z|+O(1)\) at infinity. Applying Green's formula to this everywhere smooth affine norm gives the second identity of \eqref{eq:P21}. The final osculating space is constant, so one may take \(\mathcal N_d=1\).
\end{proof}

\begin{proposition}[Projective rigidity in a common coordinate]\label{prop:synchronized-projective-rigidity}
Suppose that the Frenet sequences of one or finitely many full holomorphic seeds lie in mutually orthogonal constant spaces, and that the sum of the metrics of their respective interior members \(F^\alpha_{p_\alpha}\) is a constant-curvature immersion metric. Then there exist a single spherical coordinate \(z\) and constant unitary isomorphisms \(U_\alpha\) such that
\begin{equation}
F^\alpha_j=U_\alpha V_j^{(d_\alpha)},\qquad
\lambda^\alpha_j=\frac{(j+1)(d_\alpha-j)}{(1+|z|^2)^2}.
\label{eq:P23}
\end{equation}
Here the seed vector of \(V_0^{(d)}\) is
\[
v_0^{(d)}=(\sqrt{\tbinom d0},\sqrt{\tbinom d1}z,\ldots,z^d),
\quad v_{j+1}^{(d)}=\partial v_j^{(d)}-(\partial\log\|v_j^{(d)}\|^2)v_j^{(d)}.
\]
In particular,
\begin{equation}
g_{\mathrm{FS}}(F^\alpha_{p_\alpha})=
\bigl[d_\alpha+2p_\alpha(d_\alpha-p_\alpha)\bigr]g_0,
\label{eq:P24}
\end{equation}
and all nonterminal line arrows are nowhere zero.
\end{proposition}

\begin{proof}
The orthogonal constant blocks make the projections and their derivatives block diagonal. Hence the total metric is exactly the sum of the constituent projective-line metrics, without cross terms. This metric is smooth, positive definite, and of constant curvature on the sphere. Gauss--Bonnet gives positive curvature, so a conformal coordinate for the round sphere makes it \(Ag_0\). Only this single common coordinate is chosen; the components are not reparametrized independently.

By \eqref{eq:P20}--\eqref{eq:P21}, the coefficient of the total metric is
\[
\mathcal D\log\left(
\prod_\alpha \mathcal N^\alpha_{p_\alpha-1}\mathcal N^\alpha_{p_\alpha}
\right)=\frac A{(1+|z|^2)^2}.
\]
Lemma~\ref{lem:many-round-norm-factors} makes all the saturated norms round simultaneously. Thus the two adjacent ratios \(\lambda_{p-1},\lambda_p\) in each chain are already constant multiples of \(\rho=(1+|z|^2)^{-2}\). Apply the Toda equation in \eqref{eq:P19} successively toward both endpoints. If \(\lambda_j=c_j\rho\), its generic nonvanishing ensures \(c_j>0\), and
\[
c_{j+1}-2c_j+c_{j-1}=-2,\qquad c_{-1}=c_d=0.
\]
Two adjacent values determine all the actual \(\lambda_j\) successively. The endpoint conditions force the unique solution of the difference equation to be \(c_j=(j+1)(d-j)\). The identities initially hold on the regular set and then extend smoothly. Thus all the arrows are automatically nowhere zero, including at infinity.

In particular, \(\mathcal D\log\|f_0\|^2=d\rho\). Integration to determine the degree, followed by harmonicity of the norm ratio on the sphere, gives \(\deg f_0=d\) and \(\|f_0\|^2=C(1+|z|^2)^d\). Writing \(f_0=\sum_{a=0}^du_az^a\) and comparing coefficients after polarization gives
\[
H(u_a,u_b)=C\binom da\delta_{ab}.
\]
Consequently \(f_0=\sqrt C\,Uv_0^{(d)}\), where \(U\) is a unitary isomorphism onto the corresponding full constant space. The Frenet recursion commutes with constant unitary transformations, giving \eqref{eq:P23}. Adding the squared norms of the adjacent arrows yields \eqref{eq:P24}. Every reconstruction takes place in the same coordinate \(z\), ruling out a relative M\"obius parameter between the components.
\end{proof}

\section{Classification in complex quadrics}\label{sec:real}
\subsection{Maximal isotropic extensions and polynomial frames}

\begin{lemma}[Three holomorphic isotropic subbundles]\label{lem:three-holomorphic-bundles}
Let
\[
F=\bigoplus_{i<0}E_i,\qquad \operatorname{rank}F=m.
\]
Then \(F\) is holomorphic, \(B(F,F)=B(F,\partial F)=0\), and
\begin{equation}
V=F\mathbin{\perp}E\mathbin{\perp}\bar F,\qquad
\partial F\subset F\oplus E.
\label{eq:R4}
\end{equation}
Denote the two natural isotropic lines of the oriented central real plane by \(L,\bar L\). The two maximal isotropic extensions
\[
F_+=F\oplus L,\qquad F_-=F\oplus\bar L
\]
are holomorphic subbundles, and there is a holomorphic Hermitian isometric isomorphism
\begin{equation}
\det F_+\otimes\det F_-\simeq(\det F)^{\otimes2}.
\label{eq:R5}
\end{equation}
\end{lemma}

\begin{proof}
Equation \eqref{eq:C2} immediately gives \(\bar\partial F\subset F\) and \(\partial F\subset F\oplus E\), so \(F\) is holomorphic. Orthogonality from the full Gauss flag gives \eqref{eq:R4}, and \(B(s,t)=H(\bar s,t)\) gives the two bilinear isotropy identities.

The bundle \(F^{\perp_B}\) is holomorphic and equals \(F\oplus E\). The quotient \(\mathcal Q=F^{\perp_B}/F\) is a nondegenerate rank-two holomorphic orthogonal bundle. The null cone of its quadratic form consists of two distinct lines in each fiber. The two simple roots in a local holomorphic frame yield two holomorphic isotropic lines. The original oriented plane supplies their global labels \(L,\bar L\), so their inverse images \(F_+,F_-\) are holomorphic.

Endow the quotient with its quotient Hermitian metric, which identifies it isometrically with \(E\) by \eqref{eq:R4}. If \(l\in L\) is a unit vector, then \(\bar l\in\bar L\) is also a unit vector and \(B(l,\bar l)=1\). Thus the nondegenerate pairing induced by \(B\) between the two quotient lines is a Hermitian isometry. Tensoring the determinant identities of the two holomorphic exact sequences and using this pairing gives \eqref{eq:R5}. The isomorphism is everywhere nonvanishing; in particular, no additional vanishing factor occurs at ramification points of the auxiliary arrows.
\end{proof}

\begin{lemma}[Round norms of maximal isotropic extensions]\label{lem:real-round-extensions}
The primitive Pl\"ucker lifts \(p_+,p_-\) of the two maximal isotropic extensions in the real case satisfy
\begin{equation}
\|p_\pm(z)\|^2=C_\pm(1+|z|^2)^{D_\pm},\quad
D_++D_-=2D.
\label{eq:R6}
\end{equation}
Their normalized homogeneous lifts \(p_0=p_F,p_+,p_-\) satisfy
\begin{equation}
\|p_0(\xi)\|^2=\|\xi\|^{2D},\qquad
\|p_\pm(\xi)\|^2=\|\xi\|^{2D_\pm}.
\label{eq:R7}
\end{equation}
\end{lemma}

\begin{proof}
The isometric holomorphic determinant isomorphism of the preceding lemma first gives \(D_++D_-=2D\). Regard each lift as a nowhere-vanishing global section of the determinant line tensored with \(\mathcal O(D_\bullet)\). Their tensor ratio is a nowhere-vanishing holomorphic function on the sphere, hence constant. Therefore \(\|p_+\|^2\|p_-\|^2=C\|p_F\|^4\). The round Pl\"ucker norm \eqref{eq:C8} and the factorization identity \eqref{eq:C14} give \eqref{eq:R6}; homogenization gives \eqref{eq:R7}. This step applies only to the symmetric rank-two quotient, and the same norm factorization cannot be assumed for an arbitrary holomorphic line of the quaternionic quotient.
\end{proof}

\begin{lemma}[Polynomial horizontal frame]\label{lem:polynomial-horizontal-frame}
Over the standard Hopf projection \(\pi:S^3\to(S^2,g_0)\), there exists a global unit polynomial vector function \(l(\xi)\) with values in the pullback of \(L\), satisfying
\begin{equation}
B(l,l)=0,\quad H(l,\bar l)=0,\quad
E=\mathbb Cl\oplus\mathbb C\bar l,\quad
l(e^{it}\xi)=e^{iqt}l(\xi),\quad q=D_+-D.
\label{eq:R9}
\end{equation}
For every real Hopf-horizontal vector \(X\), one has \(dl(X)\perp E\). Let \(T(\xi)=i\xi\) be the unit vertical Killing field and let \(\eta\) be the Hopf contact form with \(\eta(T)=1\). Then
\begin{equation}
\alpha:=H(l,dl)=iq\eta,\qquad \operatorname{div}\alpha=0.
\label{eq:R10}
\end{equation}
\end{lemma}

\begin{proof}
On \(S^3\), the three vectors in \eqref{eq:R7} are unit and decomposable. The exterior multiplication map \(v\mapsto p_0\wedge v\) restricts to an isometry on \(F^\perp\). Since \(p_+\) spans \(\det(F\oplus L)\), define
\begin{equation}
l=(v\mapsto p_0\wedge v)^*p_+,\qquad p_+=p_0\wedge l.
\label{eq:R11}
\end{equation}
The adjoint contraction uses only the coefficients of \(\bar p_0\), so each coordinate of \(l\) is polynomial in \(u,v,\bar u,\bar v\), with no division. It is a unit vector in \(L\), and isotropy and conjugation give \eqref{eq:R9}. The difference of the homogeneous degrees gives its weight \(q\); no global nonvanishing section of \(L\) over the base sphere is required.

For any homogeneous holomorphic vector polynomial satisfying \(\|p(\xi)\|^2=\|\xi\|^{2d}\), differentiating the full norm identity and its polarization gives
\[
H(p,dp(X))=dH(\xi,X)\quad(\|\xi\|=1).
\]
A Hopf-horizontal vector satisfies \(H(\xi,X)=0\). Differentiating \eqref{eq:R11} and pairing with \(p_+\) gives \(H(l,dl(X))=0\). On the other hand, differentiation of \(B(l,l)=0\) gives \(B(l,dl(X))=H(\bar l,dl(X))=0\). Hence \(dl(X)\perp E\).

Thus the horizontal component of \(\alpha\) vanishes, while its vertical component is \(\alpha(T)=iq\) by the weight identity, proving the first equation in \eqref{eq:R10}. Since \(T\) is a Killing field on the unit three-sphere, it has zero divergence, and therefore \(\operatorname{div}\alpha=iq\operatorname{div}T=0\). This divergence identity will ensure that the diagonal Laplacian coefficient is real.
\end{proof}

\subsection{Harmonic splitting at the center and along the full chain}

\begin{lemma}[Constant diagonal term and polynomial coupling]\label{lem:constant-diagonal-and-polynomial-coupling}
The unit polynomial frame in the real case satisfies
\begin{equation}
\Delta_3l=-cl+b\bar l,\quad c=2D+q^2>0,\quad b\in\mathscr A.
\label{eq:R12}
\end{equation}
The coefficient \(b\) is constant, and \(b=0\) if \(q\ne0\).
\end{lemma}

\begin{proof}
The preceding frame lemma gives \(dl\perp E\) in horizontal directions, whereas \(dl(T)=iql\). The normal part of the common harmonic frame identity thus vanishes, giving \(\Delta_3l\in E\). Set \(\alpha=H(l,dl)=iq\eta\). Since \(T\) is Killing, \(\operatorname{div}\alpha=0\), and consequently
\begin{equation}
H(l,\Delta_3l)=\operatorname{div}\alpha-\|dl\|^2=-\|dl\|^2.
\label{eq:R14}
\end{equation}
This also determines the imaginary part of the diagonal coefficient, which does not follow from unit length alone. For each real unit horizontal vector, the projection trace formula gives \(2\|dl(X)\|^2=g_G(E)(d\pi X,d\pi X)=2D\). The vertical direction contributes \(q^2\), so \(\|dl\|^2=2D+q^2\). The remaining coefficient \(b=H(\bar l,\Delta_3l)\) is polynomial, proving \eqref{eq:R12}.

Put \(d=\deg l=\deg\bar l\). If \(b\ne0\), the degree lemma applied to \(b\bar l=\Delta_3l+cl\) gives \(\deg b+d\leq d\), so \(b\) is constant. The Laplacian \(\Delta_3\) commutes with the Hopf circle action, and \(l\) has weight \(q\), so \(b\) has weight \(2q\). A constant of nonzero weight must vanish.
\end{proof}

\begin{lemma}[Harmonic splitting of the central layer]\label{lem:central-harmonic-splitting}
The central bundle admits a global parallel orthogonal splitting \(E=L_0\oplus M_0\) into two lines, each defining a conformal harmonic immersion of constant curvature. They can be chosen so that conjugation either interchanges them or preserves them individually.
\end{lemma}

\begin{proof}
First we explain the passage from an eigenvalue equation for a particular Hopf lift to projective harmonicity. For a unit vector \(s\), put \(P_s=ss^*\). Differentiating the projection gives
\begin{equation}
(I-P_s)(\Delta_3P_s)s=(I-P_s)\Delta_3s
+2\sum_a(I-P_s)ds(e_a)H(ds(e_a),s).
\label{eq:R16}
\end{equation}
If \(s=l\), equation \eqref{eq:R10} implies that only the vertical term in the sum may be nonzero. But \(dl(T)=iql\), so this term also vanishes. Thus if \(\Delta_3l\) is a scalar multiple of \(l\), the projection \(P_s\) defines a harmonic projective map. As \(P_s\) is constant along Hopf fibers, the same tension trace formula shows that it descends to a harmonic map on the base sphere.

If \(q\neq0\), Lemma~\ref{lem:constant-diagonal-and-polynomial-coupling} gives \(b=0\). Set \(L_0=\mathbb Cl\) and \(M_0=\mathbb C\bar l\). Both are globally defined on the base sphere, and \eqref{eq:R16} proves their harmonicity. Horizontal parallelism shows that the central induced connection preserves both lines. Their metrics have already been computed as \(Dg_0\), so both are conformal immersions of constant curvature. Conjugation interchanges the two lines.

If \(q=0\), the vector \(l\) is invariant along the fibers and is therefore a global vector on the base sphere. After a constant phase change we may assume that \(b\) is real and nonnegative (if \(b=0\), any phase suffices). Put
\[
x=(l+\bar l)/\sqrt2,\qquad
y=(l-\bar l)/(\sqrt2\,i).
\]
These are global real orthonormal vectors, parallel for the central connection, and
\begin{equation}
\Delta_3x=-(c-b)x,\qquad \Delta_3y=-(c+b)y.
\label{eq:R17}
\end{equation}
These are also eigenvalue equations on the base sphere. By unit length, \(\|dx\|_{g_0}^2=c-b\) and \(\|dy\|_{g_0}^2=c+b\), both nonnegative constants. They are harmonic maps into spheres. Since the connection forms of their real unit lifts vanish, \eqref{eq:R16} also proves harmonicity of the projective lines \(\mathbb Cx\) and \(\mathbb Cy\).

If one of these constants were zero, the corresponding vector would be constant, and \(A'_E\) would vanish identically on that central line. The first Gauss image would have generic rank at most one, contradicting irreducibility. Thus both constants are positive. The Hopf differential of a harmonic map from a sphere is holomorphic and must vanish, since the sphere has no nonzero holomorphic quadratic differentials. Both projective lines are therefore conformal, with constant positive energy densities and induced metrics \((c-b)g_0/2\) and \((c+b)g_0/2\), respectively. Hence both are immersions of constant curvature. Set \(L_0=\mathbb Cx\), \(M_0=\mathbb Cy\); conjugation preserves them individually.
\end{proof}

\begin{proposition}[Geometric splitting in the real case]\label{prop:geometric-splitting}
In the real case the full harmonic sequence always admits a geometric orthogonal rank-one splitting. The two constant-curvature central lines can be chosen so that conjugation either interchanges the full chains and their constant spanning spaces or preserves each chain and its spanning space. There are no nonsplit objects in the real case.
\end{proposition}

\begin{proof}
Lemma~\ref{lem:central-harmonic-splitting} supplies parallel central lines that are individually harmonic. Lemma~\ref{lem:common-curvature-and-propagation} therefore gives a geometric orthogonal splitting of the full chain into constant spanning spaces. Complex conjugation reverses the Gauss directions. Uniqueness of the saturated images determines its action on the full chains from its action on the central lines, whether interchanging or preserving them. This is a splitting compatible with the actual connections and Gauss arrows.
\end{proof}

\subsection{Real-structure rigidity and identification with standard models}

\begin{lemma}[Uniqueness of the real structure on a middle line]\label{lem:real-structure-uniqueness}
Any two antiunitary maps preserving the same full middle Veronese line at every point differ by a constant phase.
\end{lemma}

\begin{proof}
If antiunitary maps \(S,T\) both preserve each middle line, then \(T^{-1}S\) is unitary, and every image line is one of its eigenlines. The projectivizations of the finitely many distinct eigenspaces of a unitary operator are disjoint. Connectedness of the curve forces its image to lie in one of them. Fullness forces that eigenspace to be the entire ambient space, so \(T^{-1}S\) is scalar. Thus \(S\) and \(T\) differ by a constant phase.
\end{proof}

\begin{proposition}[Two normal forms in the real case]\label{prop:two-real-normal-forms}
Under the standing hypotheses, there exists a common round spherical coordinate in which, up to a constant real orthogonal ambient transformation, the associated real plane has one of the following forms:

\begin{enumerate}
\item \(E=UV_p^{(m)}\oplus\overline{UV_p^{(m)}}\), \(1\leq p\leq m-1\), \(W\perp\bar W\), \(V=W\oplus\bar W\), \(\dim W=m+1\);
\item \(E=\mathbb CX_k\oplus\mathbb CX_h\), where \(k,h\geq1\) and \(k+h=m\); the two terms lie in the complexifications of orthogonal full constant real spaces of dimensions \(2k+1\) and \(2h+1\), respectively.
\end{enumerate}

All unitary or real orthogonal embedding parameters can be absorbed into a single constant real orthogonal ambient transformation.
\end{proposition}

\begin{proof}
Apply Proposition~\ref{prop:geometric-splitting} and Lemma~\ref{lem:two-full-holomorphic-seeds}. Proposition~\ref{prop:synchronized-projective-rigidity} recovers the two standard Veronese chains in a common coordinate.

If conjugation interchanges the branches, then \(W_2=\bar W_1\), so the two spaces have the same dimension. Since \(\dim V=2m+2\), both dimensions are \(m+1\). The first central line is \(UV_p^{(m)}\) and the second is its conjugate. The interior-index condition gives \(1\leq p\leq m-1\). The constant space \(W_1\) is totally isotropic for \(B\), since \(B(u,v)=H(\bar u,v)=0\). A unitary isomorphism \(U\) from the standard maximal isotropic space to \(W_1\), together with \(\bar U\), gives a complex-linear unitary map of the entire ambient space commuting with conjugation. It is therefore the complexification of a constant real orthogonal transformation.

If conjugation preserves each branch, its nonzero index interval is symmetric under reflection about the center. The first reindexed chain must have \(d_1=2k,p_1=k\), and the second \(d_2=2h,p_2=h\), with \(k,h\geq1\) by the interior-index condition. Adding dimensions gives \(k+h=m\). Let \(U:\mathcal H_{2k}\to W_1\) be the unitary isomorphism for the first chain. The antiunitary involution \(\mathcal C=U^{-1}\,\overline{(\cdot)}\,U\) preserves the middle line. By Lemma~\ref{lem:real-structure-uniqueness}, \(\mathcal C=e^{i\theta}T_{2k}\). Multiplying \(U\) by \(e^{i\theta/2}\) leaves its projective image unchanged, and the new \(U\) satisfies
\begin{equation}
\overline{Uu}=UT_{2k}u.
\label{eq:R28}
\end{equation}
It therefore maps \(\mathcal R_{2k}\) isometrically over the reals onto the fixed real space of \(W_1\). The second chain is treated identically. The sum of these two real orthogonal maps is an orthogonal transformation of the full real ambient space. By \eqref{eq:R27}, the central lines are precisely the complex lines spanned by the two indicated real Bor\r{u}vka lifts.
\end{proof}

\subsection{Converse verification, oriented congruence, and homogeneity}

\begin{lemma}[Converse verification and complete Gauss sequences]\label{lem:models-and-complete-gauss-sequences}
All models of Proposition~\ref{prop:two-real-normal-forms} satisfy the standing hypotheses and admit oriented lifts into \(Q_{2m}\). Their full two-sided Gauss sequences are, respectively,
\begin{equation}
E_j^{\mathrm I}=UV_{p+j}^{(m)}\oplus\overline{UV_{p-j}^{(m)}},
\label{eq:R29}
\end{equation}
and, in the complexifications of the corresponding constant real blocks,
\begin{equation}
E_j^{\mathrm{II}}=U_1V_{k+j}^{(2k)}\oplus U_2V_{h+j}^{(2h)}.
\label{eq:R30}
\end{equation}
Out-of-range lines are interpreted as zero, and \(U_1,U_2\) satisfy \eqref{eq:R28}. The respective metrics are
\begin{equation}
\begin{aligned}
g_G(E^{\mathrm I})&=2[m+2p(m-p)]g_0,\\
g_G(E^{\mathrm{II}})&=2[k(k+1)+h(h+1)]g_0.
\end{aligned}
\label{eq:R31}
\end{equation}
Every nonzero rank-one arrow is nowhere zero, and the rank of every Grassmannian interlayer arrow equals the smaller of its endpoint ranks at every point.
\end{lemma}

\begin{proof}
The Frenet equations of the standard sequences and \eqref{eq:P23} give positive constant multiples of \(g_0\) as the squared arrow norms at every nonterminal layer. There are thus no isolated zeros or ramification at infinity. On the conjugate branch, \(\partial\) corresponds to the backward arrow of the original chain, giving the index \(p-j\) in \eqref{eq:R29}. In the real type both chains follow the forward recursion, yielding \eqref{eq:R30}. Distinct layers in each constant block are orthogonal, and the two blocks are orthogonal, so all distinct nonzero Gauss layers are mutually orthogonal. Both central forward arrows are nonzero, establishing irreducibility.

Each projective line is harmonic and conformal. Relative to the orthogonal constant blocks, the projection equation \([P,\Delta P]=0\) holds blockwise, and the conformal projection metrics add. Thus the central plane map is harmonic and conformal, and adding \eqref{eq:P24} gives \eqref{eq:R31}. The metric is positive definite, so the map is a minimal immersion. Its central plane is conjugation invariant and descends to the real Grassmannian. Since \(S^2\) is simply connected, it has two oriented lifts. Local total geodesy and preservation of the metric ensure that both are conformal and minimal.

In the real type we can take the oriented plane frame \((X_k,X_h)\) explicitly. In the conjugate type, a local unit vector \(u\in UV_p^{(m)}\) determines the orientation via \((\sqrt2\operatorname{Re}u,\sqrt2\operatorname{Im}u)\). A change of phase merely rotates this real orthonormal frame, so the orientation is globally defined. The overall sign convention in identifying an oriented plane with its natural isotropic line does not affect the argument below for the two lifts.

The complexification of any constant real space containing the image of the central real plane contains all its Gauss images. By \eqref{eq:R29}--\eqref{eq:R30}, these images span both constant blocks, proving real linear fullness. On each branch an interlayer arrow either is a nowhere-zero line arrow or vanishes identically at an endpoint. The supports of the two branches are contiguous intervals; the number of nonzero branches of an arrow is exactly the smaller of the endpoint ranks. Consequently all interlayer ranks are constant and maximal.
\end{proof}

\begin{lemma}[Oriented congruence and index symmetries]\label{lem:oriented-congruence-and-index-symmetries}
Under the stipulated real orthogonal ambient transformations and all conformal automorphisms of the domain, the two oriented lifts of each real-plane model above are congruent. The conjugate-type indices \(p\) and \(m-p\) are congruent, and the real-type indices \(k,h\) may be interchanged. Thus one can take \(p\leq m/2\) and \(k\leq h\), respectively.
\end{lemma}

\begin{proof}
First consider the oriented conjugate type. Using standard bases, write the full ambient space as \(W\oplus\bar W\), with \(\psi_p(z)=V_p^{(m)}(z)\subset W\) denoting one natural isotropic-line lift and \(\bar\psi_p\) the other. Let \(\tau(z)=\bar z\), fixing infinity. The standard Frenet recursion takes place over \(\mathbb R(z,\bar z)\), so its coefficients satisfy termwise
\[
v_p^{(m)}(\bar z)=\overline{v_p^{(m)}(z)}
\]
where the conjugation on the right is taken in the standard coefficient space. Complex-linearly interchanging the corresponding bases of \(W\) and \(\bar W\) gives a constant unitary map commuting with ambient conjugation, hence a real orthogonal transformation. It maps \(\psi_p\circ\tau\) to \(\bar\psi_p\). Thus the two oriented lifts are equivalent under the congruence group allowing anticonformal reparametrizations.

By \eqref{eq:R26}, \(T_mV_p^{(m)}=V_{m-p}^{(m)}\). On \(W\), define the complex-linear isometry \(u\mapsto\overline{T_mu}\in\bar W\), and extend it to \(\bar W\) by ambient conjugation. This unitary map of the full space commutes with conjugation and is again induced by a real orthogonal transformation. It maps \(\psi_p\) to \(\bar\psi_{m-p}\). Together with the preceding paragraph this identifies \(p\) and \(m-p\).

For the real type, the ambient orthogonal transformation acting by the identity on the first real block and minus the identity on the second maps \((X_k,X_h)\) to \((X_k,-X_h)\). Hence the two oriented lifts are congruent. Interchanging the real blocks may reverse the orientation, which this same transformation can correct. Thus \(k,h\) may be interchanged.

Allowing anticonformal domain transformations is essential here. If only holomorphic domain automorphisms and real ambient transformations in \(O(2m+2)\) are allowed, the degree \(2p-m\) of the natural isotropic line of the conjugate type is invariant, and \(p\) and \(m-p\) cannot in general be identified. For example, when \(m=3\), the indices \(p=1,2\) have degrees \(-1,+1\), respectively. The present congruence list is not asserted for that smaller oriented congruence group.
\end{proof}

\begin{lemma}[Depth, coincidence of models, and homogeneity]\label{lem:depth-overlap-and-homogeneity}
For the conjugate type set \(\ell=\min(p,m-p)\), and for the real type set \(\ell=\min(k,h)\). Then \(1\leq\ell\leq\lfloor m/2\rfloor\), and both types have the same rank profile: rank two for \(|j|\leq\ell\), rank one for \(\ell<|j|\leq m-\ell\), and zero otherwise. For fixed \(m,\ell\), the two types are congruent if and only if \(m=2\ell\). When \(m>2\ell\), their curvature denominators differ by \((m-2\ell)^2>0\). Models of different depths are not congruent. All models are homogeneous.
\end{lemma}

\begin{proof}
In \eqref{eq:R29}, both lines exist precisely when \(|j|\leq\min(p,m-p)\), and at least one exists precisely when \(|j|\leq\max(p,m-p)\). Equation \eqref{eq:R30} similarly gives \(\min(k,h)\) and \(\max(k,h)\). This proves the rank profile; the interior-index condition gives \(\ell\geq1\), and \(p+(m-p)=k+h=m\) gives the upper bound. The depth \(\ell\) is defined by the ranks of the sequence and is invariant under ambient isometries. Anticonformal reparametrizations reverse the Gauss directions, but the real structure makes the rank profile symmetric, so they preserve \(\ell\) as well. Thus different depths cannot be congruent.

By Lemma~\ref{lem:oriented-congruence-and-index-symmetries} we may take \(p=\ell\) and \(k=\ell,h=m-\ell\). Writing \eqref{eq:R31} as \(2D_{\mathrm I}g_0\) and \(2D_{\mathrm{II}}g_0\) gives
\begin{equation}
D_{\mathrm I}=m+2\ell(m-\ell),\quad
D_{\mathrm{II}}=\ell(\ell+1)+(m-\ell)(m-\ell+1),
\quad D_{\mathrm{II}}-D_{\mathrm I}=(m-2\ell)^2.
\label{eq:R32}
\end{equation}
Since the curvature is \(2/D\), the two types are not congruent when \(m>2\ell\).

If \(m=2\ell\), take the same standard Bor\r{u}vka model in each real-type block \(A,B\). Real isometric identifications make the central vectors \(x=X_\ell\), \(y=X_\ell\) two orthogonal copies. The constant space
\[
W=\{(a,ia)/\sqrt2:a\in\mathcal R_{2\ell}^{\mathbb C}\}
\subset A^{\mathbb C}\oplus B^{\mathbb C}
\]
satisfies \(W\perp\bar W\) and \(V=W\oplus\bar W\). The complex isometric isomorphism \(a\mapsto(a,ia)/\sqrt2\) maps the middle Veronese line to \(\mathbb C(x+iy)\). Consequently,
\[
\mathbb Cx\oplus\mathbb Cy
=\mathbb C(x+iy)\oplus\mathbb C(x-iy),
\]
which is exactly the middle-layer expression of the conjugate type. The two oriented lifts have already been shown to be congruent, so this is a genuine coincidence of the models in \(Q_{2m}\).

Finally, by \eqref{eq:R26}--\eqref{eq:R27}, the conjugate type is equivariant for the realification of the \(SU(2)\) representation on \(\operatorname{Sym}^m\mathbb C^2\); the real type is equivariant for the direct sum of the even symmetric-power real representations \(\mathcal R_{2k}\oplus\mathcal R_{2h}\). These are constant real orthogonal representations. Since the domain is \(SU(2)/U(1)\), the action is transitive and preserves the oriented central plane. All models are therefore homogeneous.
\end{proof}

\section{The split case in quaternionic projective space}\label{sec:split}

\begin{proposition}[Split quaternionic models]\label{prop:quaternionic-split-models}
The geometrically split objects in the quaternionic case are precisely
\begin{equation}
E=UV_\ell^{(n)}\oplus JUV_\ell^{(n)},\quad
V=W\mathbin\perp JW,\quad W=\operatorname{im}U,\quad\dim_{\mathbb C}W=n+1,
\label{eq:S1}
\end{equation}
where \(1\leq\ell\leq n-1\). Their full Gauss layers are
\begin{equation}
E_j=UV_{\ell+j}^{(n)}\oplus JUV_{\ell-j}^{(n)},
\label{eq:S2}
\end{equation}
with out-of-range terms set equal to zero, and
\begin{equation}
g_G=2[n+2\ell(n-\ell)]g_0,\qquad
K_{\mathbb H}=4/[n+2\ell(n-\ell)].
\label{eq:S3}
\end{equation}
The indices \(\ell\) and \(n-\ell\) are congruent, and there is no other redundancy. Thus the unique representative range is \(1\leq\ell\leq\lfloor n/2\rfloor\). All models are homogeneous, and their nonzero arrows have maximal rank everywhere.
\end{proposition}

\begin{proof}
The two complementary central lines are necessarily \(L,JL\). By Lemma~\ref{lem:common-curvature-and-propagation} and the uniqueness of Gauss images, the branches satisfy \(M_j=JL_{-j}\). Distinct layers are orthogonal, as are the two branches in each layer, so their constant spanning spaces satisfy \(W\perp JW\). Fullness forces their sum to be \(V\), hence both have dimension \(n+1\). Lemma~\ref{lem:two-full-holomorphic-seeds} gives the holomorphic seed of the first chain and its interior central index \(1\leq\ell\leq n-1\).

Relative to the orthogonal constant blocks, \(P_E=P_L\oplus P_{JL}\). Projection metrics add, and antiunitary maps preserve the metric, so \(g_G(E)=2g_{\rm FS}(L)\). Applying Proposition~\ref{prop:synchronized-projective-rigidity} to the single component \(L\) yields \eqref{eq:S1}, since constant curvature of the original map implies constant curvature of the metric of \(L\). The Frenet equations in both directions give \eqref{eq:S2}, and the common scalar formula gives \eqref{eq:S3}. Any such embedding \(U\), together with \(JU\), extends to a unitary isomorphism of the full ambient space commuting with \(J\), so there are no additional embedding parameters.

Conversely, construct the model from the standard Veronese sequence and \(W\perp JW\). Equation \eqref{eq:S2} is its actual Gauss sequence, with mutually orthogonal layers. The interior index makes the first arrow generically rank two, and the positive standard norm formulas show that it has rank two everywhere and that all interlayer arrows have maximal possible rank. The block-diagonal harmonic equation and conformal metric prove harmonicity and conformality; the positive metric \eqref{eq:S3} gives a minimal immersion. Any constant quaternionic subspace containing the central image contains all Gauss layers and therefore \(W\oplus JW=V\), proving fullness.

The antiunitary map \(T_n\) of Lemma~\ref{lem:veronese-real-form}, defined for every degree, satisfies \(T_nV_\ell^{(n)}=V_{n-\ell}^{(n)}\). On \(W\) define the complex-linear isometry \(A=JU T_nU^{-1}:W\to JW\) and extend it by \(A(Jw)=JA(w)\). This unitary map commutes with \(J\) and maps the model \eqref{eq:S1} with index \(\ell\) to that with index \(n-\ell\). For \(1\leq\ell\leq\lfloor n/2\rfloor\), the quantity \(n+2\ell(n-\ell)\) is strictly increasing, so distinct indices have distinct curvatures and are not congruent. The standard \(SU(2)\) action on \(W\), together with its \(J\)-conjugate action on \(JW\), defines a unitary symplectic representation for which the central orbit is equivariant. Thus all models are homogeneous.
\end{proof}

\section{The nonsplit case in quaternionic projective space}\label{sec:nonsplit}
\subsection{Non-unit frames and spectral invariants}

\begin{definition}[Conventions for the nonsplit case]\label{def:quaternionic-nonsplit-scope}
From now on we fix the quaternionic case \(\sigma=J\), \(V=\mathbb C^{2n+2}\), and assume that the central bundle has no parallel complex line, or equivalently that the full chain is geometrically nonsplit. We retain the notation \(F,P,D,Z,\bar Z,T,\mathscr A,\mathscr K\) of Section~\ref{sec:common}. In this section all bundles and projections are pulled back to \(S^3\).
For every layer put \(P_j=P_{E_j}\), and define
\[
 \mathcal B_j=(I-P_j)(ZP_j)P_j,\qquad
 \mathcal G_j=\mathcal B_j^*\mathcal B_j,
\]
\[
 \mathcal R_j=[\nabla^{E_j}_{\bar Z},\nabla^{E_j}_Z]-i\nabla^{E_j}_T
              =P_j[\bar ZP_j,ZP_j]P_j.
\]
The second equality is the projection curvature formula using
\([\bar Z,Z]=iT\); the bracket term removes the derivative along the
vertical direction. On the chart \(z=\xi_1/\xi_0\), \(Zz=\xi_0^{-2}\),
so \(\mathcal B_j=(Zz)\pi^* A_j\) and
\(\mathcal G_j=|Zz|^2\pi^*(A_j^*A_j)\),
\(\mathcal R_j=|Zz|^2\pi^*R_j\), with
\(|Zz|^2=(1+|z|^2)^2\). Hence \eqref{eq:C6} becomes
\begin{equation}\label{eq:hopf-layer-curvature}
 \mathcal R_j=\mathcal G_j-\mathcal B_{j-1}\mathcal B_{j-1}^*.
\end{equation}
In any frame with connection matrices \(\Gamma_{j,\mathcal X}\),
\[
 \mathcal R_j^{U_j}=\bar Z\Gamma_{j,Z}-Z\Gamma_{j,\bar Z}
 +[\Gamma_{j,\bar Z},\Gamma_{j,Z}]-i\Gamma_{j,T}.
\]
We omit the index zero on \(\mathcal B_0,\mathcal G_0,\mathcal R_0\);
in particular \(\mathcal G|_E=(1+|z|^2)^2\pi^*\mathcal G_+\).
The operators are extended by zero off their supporting bundles. The notation \(\mathsf H\) is reserved for the representation weight operator used later.
\end{definition}

\begin{lemma}[Non-unit polynomial central frame]\label{lem:nonunit-central-frame}
There is a nowhere-zero polynomial section \(l\) of the pulled-back center and an integer \(q\), with
\begin{equation}
P\bar Zl=0,\quad PZ(Jl)=0,\quad Tl=iq l,\quad T(Jl)=-iq Jl.
\label{eq:H14}
\end{equation}
Set \(W=(l,Jl)\), \(\varrho=l^*l>0\). Then \(W^*W=\varrho I_2\), and its connection matrices are
\begin{equation}
\Gamma_Z=\begin{pmatrix}\alpha&0\\ \beta&0\end{pmatrix},\quad
\Gamma_{\bar Z}=\begin{pmatrix}0&-\beta^*\\0&\alpha^*\end{pmatrix},\quad
\Gamma_T=\operatorname{diag}(iq,-iq),
\label{eq:H15}
\end{equation}
where \(\alpha=Z\varrho/\varrho\), \(\beta=(Jl)^*Zl/\varrho\) are in \(\mathscr K\) and \(\deg\alpha\leq0\).
\end{lemma}

\begin{proof}
The holomorphic subbundles \(F\) and \(F^{\perp_\omega}\) are rational subspaces in a rational affine trivialization: the former is recovered from its rational Pl\"ucker coordinates, and the latter is a kernel of rational linear equations. Over \(\mathbb C(z)\) choose a vector in \(F^{\perp_\omega}\) not in \(F\), and adjoin it to \(F\). Its rational Grassmannian map extends holomorphically over the sphere by taking primitive Pl\"ucker coordinates; denote this saturated rank-\(n+1\) subbundle by \(F_+\). The inclusions \(F\subset F_+\subset F^{\perp_\omega}\) extend by continuity. Thus \(F_+/F\) is a holomorphic line in \eqref{eq:C3}.

Let \(p_+\) be a saturated homogeneous holomorphic Pl\"ucker lift of \(F_+\), of degree \(D+q\). Contract with the unit vector \(p_F\) on \(S^3\):
\begin{equation}
l=\iota_{p_F^*}p_+,\qquad p_+=p_F\wedge l.
\label{eq:H16}
\end{equation}
This is polynomial, nowhere-zero, and lies in \(E\). Since \(\bar Zp_F=\bar Zp_+=0\), differentiating \eqref{eq:H16} gives \(\bar Zl\in F\), proving \eqref{eq:H14}. The two Pl\"ucker degrees give its Hopf weight \(q\). Antiunitarity gives \(l\perp Jl\), equal norms, and the remaining assertions in \eqref{eq:H14}. Differentiating \(\varrho\) gives \(Z\varrho=l^*Zl\), so the coefficient of \(l\) in \(PZl\) is \(\alpha\). Quaternionic compatibility gives \eqref{eq:H15}. The quotient degree bound follows from \(\deg Z\varrho\leq\deg \varrho\).
\end{proof}

\begin{lemma}[Constancy of the central spectrum]\label{lem:central-spectrum}
Put
\[
\mathcal B=(I-P)(ZP)P,\quad \mathcal G=\mathcal B^*\mathcal B,\quad
\mathcal R=P[\bar ZP,ZP]P.
\]
Then
\begin{equation}
\operatorname{tr}_E \mathcal G=D,\quad \mathcal G +J\mathcal G J^{-1}=DP,\quad
\mathcal R=2\mathcal G -DP.
\label{eq:H17}
\end{equation}
For a nonsplit center the eigenvalues of \(\mathcal R|_E\) are distinct constants \(r,-r\), with \(r>0\), and the eigenvalues \(h_1,h_2\) of \(\mathcal G |_E\) are distinct positive constants. In particular \(\mathcal B\) has rank two everywhere, not only generically.
\end{lemma}

\begin{proof}
The Hopf normalization of \eqref{eq:C9} gives \(\operatorname{tr}\mathcal G=D\). Equation \eqref{eq:C4} and the induced curvature identity give \eqref{eq:H17}. In particular \(\mathcal R\) is a polynomial Hermitian traceless endomorphism of \(E\), and \(J\mathcal RJ^{-1}=-\mathcal R\).

The pulled-back harmonic projection satisfies \([P,\Delta_3P]=0\): harmonicity is conformally invariant on the base, and the Hopf map is a Riemannian submersion with geodesic fibers. Since \(TP=0\), \eqref{eq:C10} gives
\begin{equation}
(I-P)(\bar ZZP)P=0.
\label{eq:H18}
\end{equation}
For any local section \(l\) of \(E\) with \(P\bar Zl=0\), let \(N=(I-P)Zl=(ZP)l\). In particular this applies to the frame of \eqref{eq:H14}. Differentiating this identity and using \eqref{eq:H18} and \(P\bar Zl=0\) gives
\begin{equation}
(I-P)\bar ZN=0,\qquad \bar ZN=-\mathcal G l.
\label{eq:H19}
\end{equation}
Indeed, \(ZP\) interchanges \(E\) and \(E^\perp\), so its application to \(\bar Zl\) has no normal component; the central component of \(\bar ZN\) is \(-P(\bar ZP)N=-\mathcal G l\).

From \eqref{eq:H15} and \eqref{eq:C10}, the curvature matrix in \(W\) is
\begin{equation}
\mathcal R^{W}=
\begin{pmatrix}
\bar Z\alpha-|\beta|^2+q&Z\beta^*+\alpha\beta^*\\
\bar Z\beta+\alpha^*\beta&-Z\alpha^*+|\beta|^2-q
\end{pmatrix}.
\label{eq:H20}
\end{equation}
Differentiate \(Zl=\alpha l+\beta Jl+N\), insert \eqref{eq:H19} and \(\mathcal G=(DP+\mathcal R)/2\), and use the first column of \eqref{eq:H20}. This gives the exact vector identity
\begin{equation}
\begin{split}
|\beta|^2l={}&2\bar ZZl-2\alpha\bar Zl-2\beta\bar Z(Jl)\\
&-(\bar Z\alpha-D-q)l-(\bar Z\beta-\alpha^*\beta)Jl.
\end{split}
\label{eq:H21}
\end{equation}
Suppose \(\beta\ne0\), and set \(d=\deg l\), \(k=\deg\beta\). If \(k>0\), the left side has degree \(2k+d\), by scalar degree additivity and \(\deg\beta^*=k\). Every term on the right has degree at most \(d+k\), since \(\deg\alpha\leq0\) and the fields preserve the degree filtration. This is impossible. Thus \(\deg\beta\leq0\); if \(\beta=0\) the same conclusions below hold directly.

All entries of \eqref{eq:H20} have nonpositive rational degree. Therefore \(\operatorname{tr}((\mathcal R^W)^2)\) has degree at most zero. This is the basis-independent polynomial \(\operatorname{tr}(\mathcal R^2)\), so it is a constant. Hermitian traceless rank-two linear algebra now gives constant eigenvalues \(r,-r\). If \(r=0\), the central connection is flat on the sphere, hence has a global parallel frame by parallel transport and simple connectedness. That contradicts nonsplitting. Finally \(h_1=(D+r)/2\), \(h_2=(D-r)/2\); both are positive because their values are constant and generic rank is two.
\end{proof}

\begin{lemma}[Constancy of spectral invariants of the adjacent layer]\label{lem:adjacent-spectrum}
The projection \(P_1\) onto \(E_1\) is polynomial. If \(\mathcal B_1:E_1\to E_2\) is the next Hopf forward arrow and \(\mathcal G_1=\mathcal B_1^*\mathcal B_1\), then the following quantities are constant:
\begin{equation}
\operatorname{tr}_{E_1}\mathcal G_1,\qquad\det_{E_1}\mathcal G_1.
\label{eq:H22}
\end{equation}
This also holds when the next rank is one or zero.
\end{lemma}

\begin{proof}
Extend the inverse of \(\mathcal G\) by zero on \(E^\perp\). The rank-two characteristic equation gives
\begin{equation}
\mathcal G^{-1}=\frac{DP-\mathcal G}{h_1h_2},\qquad P_1=\mathcal B \mathcal G^{-1}\mathcal B^*.
\label{eq:H23}
\end{equation}
Both are polynomial. Use \(W_0=W=(l,Jl)\) and \(W_1=\mathcal B W_0\), polynomial frames of the two bundles. If \(\mathcal G W_0=W_0M\), \eqref{eq:H17} and \eqref{eq:H20} give
\begin{equation}
\deg M\leq0,\quad \det M=h_1h_2,\quad\deg M^{-1}\leq0,
\qquad W_1^*W_1=\varrho M.
\label{eq:H24}
\end{equation}
Holomorphicity of the Gauss arrow in Hopf notation is
\begin{equation}
\nabla^{E_1}_{\bar Z}(\mathcal B u)=\mathcal B \nabla^E_{\bar Z}u.
\label{eq:H25}
\end{equation}
It follows either from \eqref{eq:H18} by projection or from the flat off-diagonal equation. Also \(T\mathcal B=-2i\mathcal B\). Consequently
\begin{equation}
\Gamma_{1,\bar Z}=\Gamma_{0,\bar Z},\qquad
\Gamma_{1,T}=\Gamma_{0,T}-2iI.
\label{eq:H26}
\end{equation}
Their rational degrees are nonpositive by \eqref{eq:H15} and \eqref{eq:H21}. With \(G_1:=W_1^*W_1=\varrho M\), metric compatibility gives
\begin{equation}
\Gamma_{1,Z}=G_1^{-1}ZG_1-G_1^{-1}\Gamma_{1,\bar Z}^*G_1.
\label{eq:H27}
\end{equation}
If \(\deg \varrho=k\), then \(\deg G_1\leq k\) and \(\deg G_1^{-1}\leq-k\), so \eqref{eq:H27} has degree at most zero. The curvature matrix
\[
\mathcal R_1^{W_1}=\bar Z\Gamma_{1,Z}-Z\Gamma_{1,\bar Z}
+[\Gamma_{1,\bar Z},\Gamma_{1,Z}]-i\Gamma_{1,T}
\]
also has degree at most zero. Equation \eqref{eq:hopf-layer-curvature} says \(\mathcal G_1=\mathcal R_1+\mathcal B \mathcal B^*\), and the matrix of \(\mathcal B \mathcal B^*\) in \(W_1\) is \(M\). Thus \(\deg \mathcal G_1^{W_1}\leq0\). On the other hand
\[
\mathcal G_1=P_1(\bar ZP_1)(ZP_1)P_1
\]
is polynomial in the ambient space. Its trace and its determinant on its rank-two supporting bundle are the polynomial invariants
\[
\operatorname{tr}_{E_1}\mathcal G_1=\operatorname{tr}_V\mathcal G_1,
\qquad
\det_{E_1}\mathcal G_1=\tfrac12[(\operatorname{tr}_V\mathcal G_1)^2-\operatorname{tr}_V(\mathcal G_1^2)].
\]
By frame independence, both have degree at most zero. They are constant, including when \(\mathcal G_1\) is singular.
\end{proof}

\subsection{Polynomial curvature frames and constant connections}

\begin{lemma}[Polynomial curvature eigenframe]\label{lem:polynomial-curvature-frame}
There is a polynomial quaternionic unitary frame \(U=(u,Ju)\) of \(E\) on \(S^3\) such that
\begin{equation}
\mathcal R^U=\operatorname{diag}(r,-r),\quad
\mathcal G^U=\operatorname{diag}(h_1,h_2),\quad
\Gamma_T=\operatorname{diag}(iq_{\mathrm c},-iq_{\mathrm c})
\label{eq:H28}
\end{equation}
for an integer \(q_{\mathrm c}\). Its horizontal connection matrix \(A=\Gamma_Z=U^*ZU\) is a traceless polynomial two-by-two matrix, and \(\Gamma_{\bar Z}=-A^*\).
\end{lemma}

\begin{proof}
The spectral projections \(P_\pm=(P\pm\mathcal R/r)/2\) are polynomial rank-one Hermitian projections. Apply \eqref{eq:C12} to \(P_+\) to get \(P_+=uu^*\), \(u^*u=1\). Quaternionic compatibility gives \(P_-=(Ju)(Ju)^*\), proving the first two assertions in \eqref{eq:H28}. Since \(P_+\) is invariant along Hopf circles, for every fixed \(\theta\) the function
\[
\chi_\theta(\xi)=u(\xi)^*u(e^{i\theta}\xi)
\]
is polynomial and has modulus one, and \(u(e^{i\theta}\xi)=\chi_\theta(\xi)u(\xi)\). Equation \eqref{eq:C11} applied to \(\chi_\theta^*\chi_\theta=1\) makes it constant in \(\xi\). The circle action then makes it a continuous character \(e^{iq_{\mathrm c}\theta}\), with \(q_{\mathrm c}\in\mathbb Z\). This proves the last assertion in \eqref{eq:H28}. For each real field, quaternionic unitarity places the connection matrix in \(\mathfrak{sp}(1)\); complexifying gives the stated traceless form and adjoint relation.
\end{proof}

\begin{lemma}[Noncommutative leading-degree rigidity]\label{lem:noncommutative-leading-degree}
In the frame \eqref{eq:H28}, \(A\) is constant. Consequently \(\Gamma_X,\Gamma_Y,\Gamma_T\) are all constant matrices.
\end{lemma}

\begin{proof}
For a real field \(\mathcal X\in\{X,Y,T\}\) put \(N_{\mathcal X}=(I-P)\mathcal X U\). Then \(\mathcal X U=U\Gamma_{\mathcal X}+N_{\mathcal X}\), \(\Gamma_{\mathcal X}^*=-\Gamma_{\mathcal X}\). Equation \eqref{eq:H17}, with \(TP=0\), gives
\begin{equation}
\sum_{\mathcal X} N_{\mathcal X}^*N_{\mathcal X}=2DI.
\label{eq:H29}
\end{equation}
Apply the common harmonic frame identity \eqref{eq:C15} with \eqref{eq:H29}. It gives
\begin{equation}
\Delta_3U=2\sum_{\mathcal X}(\mathcal X U)\Gamma_{\mathcal X}+
U\left(\sum_{\mathcal X}\mathcal X\Gamma_{\mathcal X}-\sum_{\mathcal X}\Gamma_{\mathcal X}^2-2DI\right).
\label{eq:H30}
\end{equation}
For any traceless two-by-two matrix, \(AA^*+A^*A=\operatorname{tr}(A^*A)I\). Here
\begin{equation}
\Gamma_X=A-A^*,\quad\Gamma_Y=-i(A+A^*),\quad
-\sum_{\mathcal X}\Gamma_{\mathcal X}^2=(2\operatorname{tr}(A^*A)+q_{\mathrm c}^2)I.
\label{eq:H31}
\end{equation}
If \(A\ne0\), put \(\mu=\deg A\). Moving the scalar quadratic term in \eqref{eq:H30} to one side, all other terms have degree at most \(\deg U+\mu\). Scalar degree additivity therefore gives
\begin{equation}
\deg\operatorname{tr}(A^*A)\leq \mu.
\label{eq:H32}
\end{equation}
If \(A=0\), the assertion is immediate.

Suppose \(\mu >0\) and let \(A_\mu \ne0\) denote its leading matrix over the domain \eqref{eq:C13}. The constant central curvature equation is
\begin{equation}
\bar ZA+ZA^*+[A,A^*]-i\Gamma_T=\operatorname{diag}(r,-r).
\label{eq:H33}
\end{equation}
Its degree-\(2\mu\) part and \eqref{eq:H32} imply
\begin{equation}
[A_\mu,A_\mu^*]=0,\quad\operatorname{tr}(A_\mu^*A_\mu )=0,
\quad A_\mu A_\mu^*=A_\mu^*A_\mu=0.
\label{eq:H34}
\end{equation}
Work in the fraction field of \eqref{eq:C13}. The nonzero matrices \(A_\mu\) and \(A_\mu^*\) have zero product, so \(\det A_\mu=0\). Its trace is zero, so \(A_\mu^2=0\). Write
\[
A_\mu=\begin{pmatrix}\alpha_\mu &\beta_\mu \\\gamma_\mu &-\alpha_\mu \end{pmatrix}.
\]
The two diagonal identities in \eqref{eq:H34} give
\begin{equation}
\beta_\mu \beta_\mu^*=\gamma_\mu \gamma_\mu^*=-\alpha_\mu \alpha_\mu^*\ne0.
\label{eq:H35}
\end{equation}
If one were zero, the domain property would make all three entries zero. These identities hold in the fraction field of the associated graded ring.

Let \(\Lambda=\operatorname{diag}(\sqrt{h_1},\sqrt{h_2})\). The adjacent polynomial unitary frame is \(U_1=\mathcal B U\Lambda^{-1}\). Equations \eqref{eq:H25} and unitarity give
\begin{equation}
\Gamma_{1,\bar Z}=-\Lambda A^*\Lambda^{-1},\qquad
\Gamma_{1,Z}=\Lambda^{-1}A\Lambda,
\label{eq:H36}
\end{equation}
and \(\Gamma_{1,T}=\Lambda \Gamma_T\Lambda^{-1}-2iI\) is constant. Put \(\widehat A=\Lambda^{-1}A_\mu \Lambda\), \(\kappa=\sqrt{h_2/h_1}\ne1\). Then \(\widehat A^2=0\), and \eqref{eq:H35} gives
\begin{equation}
\operatorname{tr}(\widehat A^*\widehat A )
=(\kappa-\kappa^{-1})^2\beta_\mu \beta_\mu^*\ne0.
\label{eq:H37}
\end{equation}
For nilpotent traceless two-by-two matrices \(\widehat A,\widehat A'\) over a characteristic-zero field,
\begin{equation}
\widehat A\widehat A'+\widehat A'\widehat A=\operatorname{tr}(\widehat A\widehat A')I,\quad
\det[\widehat A,\widehat A']=-\bigl(\operatorname{tr}(\widehat A\widehat A')\bigr)^2.
\label{eq:H38}
\end{equation}
Indeed the first equation is the polarized characteristic equation; using \(\widehat A^2=(\widehat A')^2=0\) gives \([\widehat A,\widehat A']^2=\bigl(\operatorname{tr}(\widehat A\widehat A')\bigr)^2I\), which proves the second. Apply this to \(\widehat A'=\widehat A^*\). Equations \eqref{eq:H37}--\eqref{eq:H38} show that \([\widehat A,\widehat A^*]\) is invertible in the fraction field.

By \eqref{eq:H36}, the leading degree-\(2\mu\) part of \(\mathcal R_1^{U_1}\) is \([\widehat A,\widehat A^*]\). Since \(\mathcal G_1^{U_1}=\mathcal R_1^{U_1}+\Lambda^2\), it has the same leading matrix. Its determinant therefore has a nonzero degree-\(4\mu\) symbol. This contradicts \eqref{eq:H22}, including the case where that determinant is identically zero. Hence \(\mu=0\), as required.
\end{proof}

\subsection{Homogeneous reconstruction}

\begin{proposition}[Homogeneous reconstruction]\label{prop:homogeneous-reconstruction}
There exists a unitary quaternionic representation \(\rho:SU(2)\to Sp(n+1)\) and a fixed quaternionic line \(E_*\) such that \(E(gU(1))=\rho(g)E_*\).
\end{proposition}

\begin{proof}
Suppose \(U_j\) is a unitary frame of \(E_j\) with constant connection matrices, and the preceding arrow has constant matrix \(C_{j-1}\). Equation \eqref{eq:hopf-layer-curvature} makes
\begin{equation}
\mathcal G_j^{U_j}=\mathcal R_j^{U_j}+C_{j-1}C_{j-1}^*
\label{eq:H39}
\end{equation}
constant. For \(j=0\), use the constant diagonal \(\mathcal G\) already obtained. If \(\mathcal G_j=0\) the chain stops. Otherwise choose a constant full-row-rank matrix \(C_j\) with \(C_j^*C_j=\mathcal G_j^{U_j}\), and define
\begin{equation}
U_{j+1}=\mathcal B_jU_j C_j^*(C_jC_j^*)^{-1}.
\label{eq:H40}
\end{equation}
Indeed, put \(D_j=\mathcal B_jU_j\) and
\(C_j^\dagger=C_j^*(C_jC_j^*)^{-1}\).
Since \(D_j^*D_j=C_j^*C_j\), we have \(\ker D_j=\ker C_j\).
The matrix \(C_j^\dagger C_j\) is the orthogonal projection onto
\((\ker C_j)^\perp\); hence \(D_jC_j^\dagger C_j=D_j\).
Also,
\[
 (D_jC_j^\dagger)^*(D_jC_j^\dagger)
 =(C_jC_j^\dagger)^*(C_jC_j^\dagger)=I.
\]
Thus \(U_{j+1}\) is a unitary frame of the next saturated image
and \(\mathcal B_jU_j=U_{j+1}C_j\).
By holomorphicity and Hopf weights,
\begin{equation}
\Gamma_{j+1,\bar Z}C_j=C_j\Gamma_{j,\bar Z},\qquad
\Gamma_{j+1,T}C_j=C_j\Gamma_{j,T}-2iC_j.
\label{eq:H41}
\end{equation}
Multiplication by the constant right inverse of \(C_j\) makes both matrices on the left constant. Unitarity then makes \(\Gamma_{j+1,Z}\) constant. This handles a rank change from two to one without an invertibility assumption. All arrow ranks have consequently become constant; there are no missing exceptional fibers in this reconstruction. Use \(J\) to frame the negative layers.

By \eqref{eq:C1} the concatenated frames form a square unitary matrix \(\mathcal U\). Its Frenet equations have only constant blocks, so
\begin{equation}
\mathcal X\mathcal U=\mathcal U M_{\mathcal X}\quad(\mathcal X\in\{X,Y,T\})
\label{eq:H42}
\end{equation}
with constant skew-Hermitian matrices. The \(J\)-pairing of frames fixes an antiunitary structure in frame coordinates, with which the three matrices commute. Commuting derivatives in \eqref{eq:H42} and using \eqref{eq:C10} gives
\begin{equation}
[M_X,M_Y]=2M_T,\quad[M_T,M_X]=2M_Y,\quad[M_T,M_Y]=-2M_X.
\label{eq:H43}
\end{equation}
These are the \(\mathfrak{su}(2)\) relations. In the identification of Subsection~\ref{sec:prelim-hopf}, write
\(g=(\xi,(-\bar\xi_1,\bar\xi_0)^{\mathsf T})\). Direct differentiation gives
\[
 Zg=g\begin{pmatrix}0&0\\1&0\end{pmatrix},\qquad
 \bar Zg=g\begin{pmatrix}0&-1\\0&0\end{pmatrix},\qquad
 Tg=g\begin{pmatrix}i&0\\0&-i\end{pmatrix}.
\]
Thus these are the left-invariant fields with the brackets used above.
Equation \eqref{eq:H43} defines a Lie algebra homomorphism, which
integrates on simply connected \(SU(2)\) to a representation \(\rho_0\).
It is unitary and quaternionic by the properties of \(M_{\mathcal X}\).
Uniqueness for \eqref{eq:H42} gives \(\mathcal U(g)=\mathcal U(e)\rho_0(g)\).
The ambient representation is
\(\rho(g)=\mathcal U(e)\rho_0(g)\mathcal U(e)^*\). Its central columns give the assertion. The central plane is invariant under the isotropy circle because it is already a bundle on the Hopf quotient.
\end{proof}

\subsection{Weight-one reduction and the two-summand mixed model}

\begin{lemma}[Weight-one reduction]\label{lem:weight-one-reduction}
For the representation obtained in Proposition~\ref{prop:homogeneous-reconstruction}, a constant change of quaternionic central frame makes
\begin{equation}
\Gamma_T=\operatorname{diag}(i,-i),\qquad
\Gamma_Z=\begin{pmatrix}0&0\\t&0\end{pmatrix},\quad t>0,\ t\ne1.
\label{eq:H47}
\end{equation}
With \(x=u(e)\), \(y=Jx\), \(\mathsf H=-i\rho_*(T)\), \(\mathsf E_-=\rho_*(Z)\), \(\mathsf E_+=-\rho_*(\bar Z)\), one has
\begin{equation}
\mathsf Hx=x,\quad \mathsf Hy=-y,\quad P\mathsf E_-x=ty,\quad P\mathsf E_+y=tx,
\label{eq:H48}
\end{equation}
and, for \(v=\|(I-P)\mathsf E_-x\|^2>0\),
\begin{equation}
\mathsf E_+\mathsf E_-x-t\mathsf E_+Jx=vx.
\label{eq:H49}
\end{equation}
\end{lemma}

\begin{proof}
Write \(A=\left(\begin{smallmatrix}\alpha&\beta\\\gamma&-\alpha\end{smallmatrix}\right)\). Its three entries have Hopf weights \(-2,-2q_{\mathrm c}-2,2q_{\mathrm c}-2\), respectively, since \(Z\) lowers weight by two. They are constants by the leading-degree lemma. Thus \(\alpha=0\). If both other entries vanished, the two central lines would be parallel, a contradiction. Hence \(q_{\mathrm c}=1\) or \(q_{\mathrm c}=-1\), with exactly one nonzero entry. Replacing \(u\) by \(Ju\), if needed, makes \(q_{\mathrm c}=1\), and a constant phase makes the lower entry \(t>0\). After this change of frame the curvature eigenvalues need not have the ordering of Lemma~\ref{lem:polynomial-curvature-frame}. The central curvature is
\begin{equation}
\mathcal R^U=[A,A^*]-i\Gamma_T
=\operatorname{diag}(1-t^2,t^2-1).
\label{eq:H50}
\end{equation}
It is nonzero, so \(t\ne1\).

The brackets \eqref{eq:C10} give \([\mathsf H,\mathsf E_\pm]=\pm2\mathsf E_\pm\), \([\mathsf E_+,\mathsf E_-]=\mathsf H\), and unitarity gives \(\mathsf E_+^*=\mathsf E_-\). Here \(\mathsf H\) is the representation weight operator, whereas \(\mathcal G=\mathcal B^*\mathcal B\) remains the Gauss Gram operator. Equation \eqref{eq:H47} gives \eqref{eq:H48}. Its first column also says \(\nabla_{\bar Z}u=0\). Apply \eqref{eq:H19} with \(l=u\) to the equivariant section \(N=\mathsf E_-x-ty\): its \(\bar Z\)-derivative at the identity is \(-\mathsf E_+N\). Since the Gauss Gram operator is diagonal in this frame, \eqref{eq:H19} gives exactly \eqref{eq:H49}. Generic irreducibility, already upgraded to everywhere rank two, gives \(v>0\).
\end{proof}

\begin{lemma}[Two irreducible summands and their mixing coefficients]\label{lem:two-summands-and-mixing}
There are integers \(a<b\) with
\begin{equation}
b-a=t,\quad ab=v,\quad a+b=n+1,
\label{eq:H51}
\end{equation}
such that the ambient quaternionic representation and its central plane are equivalent to \eqref{eq:H44}--\eqref{eq:H46}. Necessarily \(b-a\geq2\), and
\begin{equation}
\mathcal G |_E=\operatorname{diag}(ab,a^2-ab+b^2-1),\qquad D=a^2+b^2-1.
\label{eq:H52}
\end{equation}
\end{lemma}

\begin{proof}
A finite-dimensional unitary \(SU(2)\)-module splits orthogonally into irreducible modules, since the orthogonal complement of an invariant subspace is invariant. Diagonalize \(\mathsf H\), choose a highest-weight vector, and apply \(\mathsf E_-\) repeatedly. The commutator gives
\(\mathsf E_+\mathsf E_-^j w=j(d-j+1)\mathsf E_-^{j-1}w\) for a highest-weight vector \(w\) of weight \(d\). Positivity of the successive squared norms and termination force \(d\) to be a nonnegative integer. The weights are \(d,d-2,\ldots,-d\), and normalization gives the ladder-operator formulas \eqref{eq:H44}. Removing this invariant irreducible space and continuing proves the decomposition, including multiplicities. In particular, weight \(1\) occurs only when \(d=2k-1\), and \(\mathsf E_+\mathsf E_-=k^2I\) on that weight space.

Let \(x_k\) be the projection of \(x\) to an isotypic component \(\mathcal H_{2k-1}\otimes M_k\). The commuting quaternionic structure preserves this component. On its weight-one space let \(C=\mathsf E_+J\), an antilinear map. Quaternionic compatibility gives \(J\mathsf E_+=-\mathsf E_-J\), hence \(C^2=\mathsf E_+\mathsf E_-=k^2I\) there. Project \eqref{eq:H49} to obtain
\begin{equation}
(k^2-v)x_k=tCx_k.
\label{eq:H53}
\end{equation}
If \(x_k\ne0\), applying \(C\) once more, with real scalars, gives
\begin{equation}
(k^2-v)^2=t^2k^2.
\label{eq:H54}
\end{equation}
Since \(v,t>0\), the only possible positive real roots are
\[
a=(\sqrt{t^2+4v}-t)/2,\qquad b=(\sqrt{t^2+4v}+t)/2,
\]
and they satisfy \(a^2-v=-ta\), \(b^2-v=tb\). If only one root occurred, \eqref{eq:H53} would give \(Cx=cx\) for a real \(c\). Equation \eqref{eq:H48} forces \(c=t\), and \(C^2=k^2I\) then gives \(k^2=t^2\); substituting in \eqref{eq:H53} forces \(v=0\). Thus both occur, and both are positive integers.

In an isotypic component a weight-one vector is \(e_{k-1}\otimes m_k\), so its cyclic submodule is a single irreducible copy. Equation \eqref{eq:H53} makes \(Cx_a=-a x_a\), \(Cx_b=b x_b\) on the corresponding nonzero components. Since \(\mathsf E_+\) maps weight \(-1\) to weight \(1\) by the nonzero scalar \(k\), it follows that \(Jx_k\) belongs to the same cyclic copy as \(x_k\). These copies are \(J\)-invariant. Their sum is an invariant quaternionic subspace containing the central line and its entire orbit. Fullness makes it all of \(V\). Thus it contains exactly these two copies, and dimension gives \(a+b=n+1\).

Normalize the two components to unit vectors and write \(x=c_ax_a+c_bx_b\), where \(c_a,c_b>0\) are their norms. These normalized vectors still have the signs in \eqref{eq:H45}. Taking the component along \(x\) of \(\mathsf E_+Jx\) and using \eqref{eq:H48} gives
\[
t=-a c_a^2+b c_b^2,\qquad c_a^2+c_b^2=1.
\]
Since \(t=b-a\), it follows that \(c_a^2=a/(a+b)\), \(c_b^2=b/(a+b)\). Ladder bases generated from the weight-one vectors identify \(J\) exactly as in \eqref{eq:H45}, so this identifies both representation and central plane, with the prescribed relative phase.

In the weight-one normalized frame \((x,Jx)\), the first diagonal entry of \(\mathcal G\) is \(v=ab\). By \eqref{eq:H50} and \(\mathcal R=2\mathcal G -DI\), the second is \(v+t^2-1\). Their sum is \(D=2ab+(b-a)^2-1=a^2+b^2-1\), proving \eqref{eq:H52}. Finally \(t\) is a positive integer different from one by \eqref{eq:H47}, so \(b-a\geq2\).
\end{proof}

\subsection{Converse verification, congruence, and complete Gauss sequences}

\begin{lemma}[Converse verification and uniqueness up to congruence]\label{lem:converse-and-equivalence}
For every allowed \(a,b\), the explicit model \eqref{eq:H44}--\eqref{eq:H46} is a full, strongly isotropic, irreducible, nonsplit, constant-curvature conformal minimal immersion. Its curvature is given by \eqref{eq:C7} with \(D=a^2+b^2-1\). For fixed \(n\), different pairs \(a<b\), \(a+b=n+1\), \(b-a\geq2\), are inequivalent under the stipulated congruence.
\end{lemma}

\begin{proof}
Equations \eqref{eq:H44}--\eqref{eq:H45} directly show \(J^2=-I\), \(J\mathsf E_\pm=-\mathsf E_\mp J\) and \(J\mathsf H=-\mathsf HJ\), which say that \(J\) commutes with the real unitary Lie algebra action. Thus it commutes with \(SU(2)\). The plane spanned by \(x,y=Jx\) is quaternionic and is invariant under the weight circle, so its orbit is a globally defined smooth sphere.

Put \(t=b-a\), \(v=ab\), \(w=v+t^2-1\), and \(N_x=\mathsf E_-x-ty\), \(N_y=\mathsf E_-y\). Directly from \eqref{eq:H44}--\eqref{eq:H46},
\begin{equation}
P\mathsf E_-x=ty,\quad P\mathsf E_+y=tx,\quad
\mathsf E_+N_x=vx,\quad \mathsf E_+N_y=wy+tN_x.
\label{eq:H55}
\end{equation}
Indeed, the weight rule and the adjoint relation give \(P\mathsf E_-x=ty\) and \(P\mathsf E_+y=tx\), since
\[
 H(x,\mathsf E_+y)=
 -a\frac{a}{a+b}+b\frac{b}{a+b}=b-a=t.
\]
Also \(\mathsf E_+\mathsf E_-x-t\mathsf E_+Jx=vx\), checked on the two summands by \(a^2-ab=-ta\) and \(b^2-ab=tb\). Thus \(\mathsf E_+N_x=vx\). For the last equality, \(\mathsf E_+y=tx-JN_x\), \([\mathsf E_+,\mathsf E_-]=\mathsf H\), and \(\mathsf E_-JN_x=-J\mathsf E_+N_x=-vy\) give
\[
\begin{aligned}
 \mathsf E_+N_y&=\mathsf E_+\mathsf E_-y=\mathsf E_-\mathsf E_+y-y\\
 &=\mathsf E_-(tx-JN_x)-y\\
 &=t(N_x+ty)+vy-y=tN_x+wy.
\end{aligned}
\]

The normal vectors \(N_x,N_y\) have different weights \(-1,-3\), so they are orthogonal. Their squared norms are \(v,w\): \(\mathsf E_+N_x=vx\) gives \(\|N_x\|^2=v\), and \(\|\mathsf E_-y\|^2=\|\mathsf E_+y\|^2-1=t^2+v-1\). Both are positive. In the moving frame \(\rho(g)(x,y)\), its induced connection has exactly \eqref{eq:H47} and \(\Gamma_{\bar Z}=-\Gamma_Z^*\). Equation \eqref{eq:H55} says that the normal part of the \(\bar Z\)-derivative of the two forward columns is \((0,-tN_x)\). This is the forward matrix multiplied by \(\Gamma_{\bar Z}\), so it is exactly \eqref{eq:H25}. The orbit is harmonic. Its forward form has rank two everywhere.

Its Hopf differential is a holomorphic quadratic differential on the sphere and hence zero. Its strictly positive energy consequently makes it a conformal immersion, and harmonicity makes it minimal. The induced metric is round by equivariance, and its coefficient is \(g_G=2(v+w)g_0=2(a^2+b^2-1)g_0\), which proves the curvature formulas directly.

We check the full strong-isotropy condition rather than inferring it from homogeneity. At the identity the center has weights \(1,-1\), and the first forward layer has weights \(-1,-3\), with its weight-\(-1\) line orthogonal to \(y\) by construction. Every Gauss layer is equivariant, since its construction is natural. If the \(j\)-th forward layer has weights among \(1-2j,-1-2j\), its forward derivative applies \(\mathsf E_-\) and then orthogonally projects away that layer. Thus its next image has weights among \(1-2(j+1),-1-2(j+1)\). For \(j\geq2\) these are distinct from both central weights. They are orthogonal to the center; the first layer already was. The finite weight range also ensures termination. The possible weights are summarized below; an endpoint weight may be absent.
\[
\begin{array}{c|c}
\text{Layer}&\text{Possible weights}\\ \hline
E_{-2}&3,5\\
E_{-1}&1,3\\
E_0&-1,1\\
E_1&-3,-1\\
E_2&-5,-3\\
E_j\ (j\geq1)&1-2j,\,-1-2j\\
E_{-j}\ (j\geq1)&2j-1,\,2j+1
\end{array}
\]
Different weight spaces are orthogonal by unitarity. The weight \(-1\) shared by \(E_0,E_1\) is handled by the orthogonal projection in the definition of the Gauss transform; the weight \(1\) shared by \(E_{-1},E_0\) is handled by applying \(J\). Hence strong isotropy is established before using the full-flag lemma. More generally, consecutive positive layers (including \(E_1,E_2\), which share weight \(-3\)) are orthogonal by the Gauss projection, and consecutive negative layers by antiunitarity of \(J\). All other distinct layers have disjoint possible weights. This proves the required strong isotropy with the saturated convention.

The cyclic submodule generated by \(x\) is all of \(V\). Indeed its two nonzero components lie in nonisomorphic irreducibles; the Casimir has distinct eigenvalues on them, so polynomials in it separate these components, and the ladder operators generate each entire summand. Thus the orbit is quaternionically full.

Its central curvature is \eqref{eq:H50}. For \(t\geq2\) it has distinct nonzero eigenvalues, and its two eigenlines are not parallel because \([\Gamma_Z,\mathcal R^U]\ne0\). A parallel line would be preserved by curvature and hence be one of those eigenlines, a contradiction. The splitting equivalence in Lemma~\ref{lem:common-curvature-and-propagation} proves geometric nonsplitting.

The normalization construction in the previous lemma puts every object with a given pair into exactly \eqref{eq:H44}--\eqref{eq:H46}, which fixes the congruence class. For fixed \(a+b=n+1\), the numbers \(a^2+b^2-1\) strictly decrease as \(a\) increases through \(1\leq a\leq\lfloor(n-1)/2\rfloor\). Their curvatures are therefore distinct. Target isometries and domain conformal reparametrizations preserve this intrinsic constant curvature, proving inequivalence. This range also counts the classes and shows that none exist for \(n\leq2\).
\end{proof}

\begin{lemma}[Complete Gauss sequences of nonsplit models]\label{lem:quaternionic-full-gauss-description}
All Gauss layers of a nonsplit model are determined by an explicit finite-dimensional constant-matrix recursion. Using the weight basis, \(\mathsf E_-\), \(J\), and \(x\) of Definition~\ref{def:explicit-double-model}, put
\begin{equation}
S_0=\operatorname{span}_{\mathbb C}\{x,Jx\},\qquad
S_{j+1}=(I-P_{S_j})\mathsf E_-S_j\quad(j\geq0),\qquad S_{-j}=JS_j.
\label{eq:H56}
\end{equation}
Once the zero space is reached, all subsequent spaces are set equal to zero. Then
\begin{equation}
E_j(gU(1))=\rho(g)S_j\quad(j\in\mathbb Z).
\label{eq:H57}
\end{equation}
Each \(S_j\) is a sum of subspaces of fixed weight, the recursion terminates after finitely many steps, and the nonzero interlayer arrows have maximal possible rank everywhere.
The rank profile is
\begin{equation}\label{eq:mixed-rank-profile}
\operatorname{rank}_{\mathbb C} E_j=
\begin{cases}
2,& |j|\leq a,\\
1,& a<|j|\leq b-1,\\
0,& |j|\geq b.
\end{cases}
\end{equation}
\end{lemma}

\begin{proof}
The Gauss construction is natural with respect to ambient unitary transformations and holomorphic automorphisms of the domain, so every Gauss layer is equivariant. At the base point, differentiation of \(\rho(g)u\) in the \(Z\)-direction acts by \(\mathsf E_-\); taking the component orthogonal to the current layer gives \eqref{eq:H56}. The operator \(\mathsf E_-\) lowers the weight by two, and \(S_0\) has weights \(1,-1\), so \(S_j\) has weights among \(1-2j,-1-2j\). Orthogonal projection preserves the weight decomposition, and the finite lowest weight of the representation forces termination. The antiunitary map \(J\) reverses the Gauss directions, yielding the negative layers.

Strong isotropy and fullness were verified directly above, so Lemma~\ref{lem:common-gauss-flag} applies: distinct layers are orthogonal and no layers are missing. Homogeneity makes the ranks of the layers and arrows constant. The image of an arrow is the next layer by definition, and the forward ranks are nonincreasing, so each arrow has rank equal to the smaller of its endpoint ranks. The adjoint relation and \(J\) give the same conclusion for the backward layers. Thus \eqref{eq:H56} gives the actual smooth saturated subbundles at all points. To prove \eqref{eq:mixed-rank-profile}, consider the weight multiplicities. 
Indeed, the weight \(-(2k-1)\) has multiplicity two for \(1\leq k\leq a\), one for \(a<k\leq b\), and zero thereafter. It occurs only in \(S_{k-1}\) and \(S_k\) among all layers. The lower-weight line of \(S_j\) is generated by \(\mathsf E_-^j y\) for \(0\leq j\leq b-1\): at each step its lowered weight is absent from the preceding layer, so the projection leaves it unchanged. The \(b\)-summand component of \(y\) has a nonzero ladder coefficient until it reaches the lowest weight, and hence this line is nonzero. Thus \(S_{k-1}\) contributes one dimension to weight \(-(2k-1)\). Orthogonality and fullness of the flag force \(S_k\) to contribute the remaining dimension, one for \(k\leq a\) and zero otherwise. Together with its lower-weight line this gives the formula, and negative indices follow by \(J\).
\end{proof}

\section{Unified classification theorem}\label{sec:classification}

The common flag and polynomial rigidity arguments give geometric splitting in the real case and homogeneity in the nonsplit quaternionic case. The following theorem collects the normal forms and their congruence classes.

\begin{theorem}[Unified classification]\label{thm:unified-irreducible-classification}
Let \(f:S^2\to Q_n\) or \(f:S^2\to\mathbb{HP}^n\) be an irreducible, strongly isotropic, linearly full conformal minimal immersion of constant Gaussian curvature with the conventions of Section~\ref{sec:preliminaries}. Then, up to constant ambient transformations in \(O(n+2)\) for \(Q_n\) and \(Sp(n+1)\) for \(\mathbb{HP}^n\), together with conformal or anticonformal automorphisms of \(S^2\), the complete list of models is as follows. Here \(V_j^{(d)}\) denotes the standard Veronese Frenet line of Proposition~\ref{prop:synchronized-projective-rigidity}, and \(X_k\) denotes the standard real unit Bor\r{u}vka sphere of Lemma~\ref{lem:veronese-real-form}.

\begin{enumerate}
\item \textbf{Conjugate type in \(Q_{2m}\).} Here \(m\geq2\) and \(1\leq\ell\leq\lfloor m/2\rfloor\). The central plane and curvature are
\[
\begin{gathered}
E=UV_\ell^{(m)}\oplus\overline{UV_\ell^{(m)}},\qquad V=W\mathbin\perp\bar W,\quad W=\operatorname{im}U,\\
K_G=\frac{2}{m+2\ell(m-\ell)}.
\end{gathered}
\]
\item \textbf{Real type in \(Q_{2m}\).} Here \(m\geq2\) and \(1\leq\ell\leq\lfloor m/2\rfloor\). The two orthogonal constant real blocks have dimensions \(2\ell+1\) and \(2(m-\ell)+1\), and
\[
E=\mathbb CX_\ell\oplus\mathbb CX_{m-\ell},\qquad
K_G=\frac{2}{\ell(\ell+1)+(m-\ell)(m-\ell+1)}.
\]
\item \textbf{Split type in \(\mathbb{HP}^n\).} Here \(n\geq2\) and \(1\leq\ell\leq\lfloor n/2\rfloor\). The central plane and curvature are
\[
\begin{gathered}
E=UV_\ell^{(n)}\oplus JUV_\ell^{(n)},\qquad V=W\mathbin\perp JW,\quad W=\operatorname{im}U,\\
K_{\mathbb H}=\frac{4}{n+2\ell(n-\ell)}.
\end{gathered}
\]
\item \textbf{Nonsplit type in \(\mathbb{HP}^n\).} Here \(a,b\in\mathbb Z_{>0}\), \(a+b=n+1\), and \(b-a\geq2\). In the notation of Definition~\ref{def:explicit-double-model},
\[
\begin{gathered}
E_{a,b}(gU(1))=\rho(g)\operatorname{span}_{\mathbb C}\{x,Jx\}\subset \mathcal H_{2a-1}\oplus \mathcal H_{2b-1},\\
x=\sqrt{\frac{a}{a+b}}\,x_a+\sqrt{\frac{b}{a+b}}\,x_b,\qquad
K_{\mathbb H}=\frac{4}{a^2+b^2-1}.
\end{gathered}
\]
\end{enumerate}

There are no nonsplit objects in the real case and no immersions satisfying the hypotheses in odd-dimensional quadrics or in \(Q_1,Q_2\). There are no such immersions in the quaternionic case for \(n=1\). The Grassmannian metric of every model is \(g_G=2Dg_0\), where \(D\) is the denominator in the corresponding curvature formula above. For the quaternionic models, the listed curvatures are halved if the metric \(g_G\) is used instead of \(g_{\mathbb H}\).

The two types in the real case coincide precisely when \(m=2\ell\); apart from this coincidence the listed parameters give distinct congruence classes. For fixed \(Q_{2m}\) with \(m\geq2\), there are exactly \(m-1\) congruence classes. The two quaternionic families are disjoint, and within each family the listed parameters have no redundancy. For fixed \(\mathbb{HP}^n\) with \(n\geq2\), there are \(\lfloor n/2\rfloor\) split classes and \(\lfloor(n-1)/2\rfloor\) nonsplit classes, giving \(n-1\) classes in total.

All the models are homogeneous. Their complete two-sided Gauss sequences are given by \eqref{eq:R29}--\eqref{eq:R30}, \eqref{eq:S2}, and \eqref{eq:H56}--\eqref{eq:H57}, respectively, and all nonzero interlayer arrows have maximal possible rank everywhere.
\end{theorem}

\begin{proof}
Lemmas~\ref{lem:common-gauss-flag}, \ref{lem:common-round-plucker}, \ref{lem:common-hopf-polynomial-algebra}, and \ref{lem:common-harmonic-frame-identity} provide the saturated full flag, the common round spherical coordinate, the polynomial Pl\"ucker lifts, and the degree algebra in both cases.

In the real case, Proposition~\ref{prop:geometric-splitting} excludes nonsplit objects. The common projective rigidity proposition identifies both chains as standard Veronese chains in the same coordinate. Proposition~\ref{prop:two-real-normal-forms} and the lemmas on oriented congruence and coincidence of the two types exhaust the listed real models. In the quaternionic case, if a parallel central line exists, the propagation lemma and Proposition~\ref{prop:quaternionic-split-models} give the split family. Otherwise the non-unit frame, the central and adjacent spectral invariants, and the leading-degree determinant argument give constant connection matrices; Proposition~\ref{prop:homogeneous-reconstruction} then establishes homogeneity. The weight-one reduction and two-summand lemma exhaust the nonsplit family.

The two types in the real case coincide precisely when \(m=2\ell\); otherwise their curvature denominators differ by \((m-2\ell)^2\), so they are not congruent. Distinct depths have distinct Gauss rank profiles and cannot be congruent. The two oriented lifts are equivalent under the stipulated congruence group. Hence a fixed \(Q_{2m}\) has \(m-1\) classes. In the quaternionic split family the indices \(\ell,n-\ell\) have already been identified, and distinct remaining indices have distinct curvatures. The phase in the mixed model is fixed by \eqref{eq:H45}, with \(\mathsf E_+Jx_a=-ax_a\) and \(\mathsf E_+Jx_b=bx_b\), leaving no continuous mixing parameter. For fixed \(n\) the mixed parameters have distinct curvatures, and the two families are separated by geometric splitting. The split and nonsplit class counts are \(\lfloor n/2\rfloor\) and \(\lfloor(n-1)/2\rfloor\), respectively, giving \(n-1\) classes for \(n\geq2\).

Lemma~\ref{lem:models-and-complete-gauss-sequences} gives the full two-sided Gauss layers \eqref{eq:R29}--\eqref{eq:R30} in the real case. The split quaternionic layers are given by \eqref{eq:S2}, and the nonsplit layers by the explicit finite-matrix recursion \eqref{eq:H56}--\eqref{eq:H57}. Fullness, strong isotropy, rank two of the first arrow, harmonicity, conformality, and minimal immersion have all been verified in the converse constructions. Maximal rank of the nonzero arrows everywhere follows from the positive standard Frenet norm formulas or the homogeneous reconstruction, without any assumption of absence of ramification. The standard representations in the real and split quaternionic cases and the representation reconstructed from constant Frenet data in the nonsplit case give transitive \(SU(2)\) actions, so every model is homogeneous. This completes the classification in the stated irreducible setting.
\end{proof}

The numerical classification data are collected in Subsection~\ref{sec:classification-data}; the removal of the irreducibility and strong-isotropy restrictions is the subject of Section~\ref{sec:all-models}.

\subsection{Classification data and low-dimensional examples}\label{sec:classification-data}

For \(0\leq p\leq q\), denote the rank profile of the nonzero layers
\(E_0,\ldots,E_q\) by
\[
 \mathcal P(p,q)=
 (\underbrace{2,\ldots,2}_{p+1},\underbrace{1,\ldots,1}_{q-p}).
\]
The negative half is determined by \(\sigma\).
The split profiles follow from the two Frenet index intervals and the
nonsplit profile from \eqref{eq:mixed-rank-profile}.
Table~\ref{tab:classification} collects the classification data.
In both tables \(K=K_Q=K_G\) for quadrics and \(K=K_{\mathbb H}\)
for quaternionic projective spaces.

\begin{table}[htbp]
\centering\small
\caption{Classification of the strongly isotropic irreducible models.}
\label{tab:classification}
\setlength{\tabcolsep}{3.5pt}
\renewcommand{\arraystretch}{1.25}
\begin{tabular}{@{}lllll@{}}
\hline
Target & Type & \(D\) & \(K\) & Rank profile\\
\hline
\(Q_{2m}\) & Conjugate & \(m+2\ell(m-\ell)\) & \(2/D\) & \(\mathcal P(\ell,m-\ell)\)\\
\(Q_{2m}\) & Real & \(\ell(\ell+1)+(m-\ell)(m-\ell+1)\) & \(2/D\) & \(\mathcal P(\ell,m-\ell)\)\\
\(\mathbb{HP}^n\) & Split & \(n+2\ell(n-\ell)\) & \(4/D\) & \(\mathcal P(\ell,n-\ell)\)\\
\(\mathbb{HP}^n\) & Nonsplit & \(a^2+b^2-1\) & \(4/D\) & \(\mathcal P(a,b-1)\)\\
\hline
\end{tabular}

\smallskip
\parbox{0.95\linewidth}{\footnotesize For quadrics, \(m\geq2\), \(1\leq\ell\leq\lfloor m/2\rfloor\);
the two types coincide at \(m=2\ell\). For the split quaternionic type,
\(n\geq2\), \(1\leq\ell\leq\lfloor n/2\rfloor\).
For the nonsplit type, \(a+b=n+1\), \(1\leq a<b\), \(b-a\geq2\).}
\end{table}

\begin{table}[htbp]
\centering\small
\caption{All strongly isotropic irreducible classes in selected low-dimensional targets.}
\label{tab:low-dimensional}
\setlength{\tabcolsep}{6pt}
\renewcommand{\arraystretch}{1.25}
\begin{tabular}{@{}llllll@{}}
\hline
Target & Type & Parameter & \(D\) & \(K\) & Rank profile\\
\hline
\(Q_4\) & Both types & \(\ell=1\) & \(4\) & \(1/2\) & \((2,2)\)\\
\(Q_6\) & Conjugate & \(\ell=1\) & \(7\) & \(2/7\) & \((2,2,1)\)\\
\(Q_6\) & Real & \(\ell=1\) & \(8\) & \(1/4\) & \((2,2,1)\)\\
\(\mathbb{HP}^2\) & Split & \(\ell=1\) & \(4\) & \(1\) & \((2,2)\)\\
\(\mathbb{HP}^3\) & Split & \(\ell=1\) & \(7\) & \(4/7\) & \((2,2,1)\)\\
\(\mathbb{HP}^3\) & Nonsplit & \((a,b)=(1,3)\) & \(9\) & \(4/9\) & \((2,2,1)\)\\
\(\mathbb{HP}^4\) & Split & \(\ell=1\) & \(10\) & \(2/5\) & \((2,2,1,1)\)\\
\(\mathbb{HP}^4\) & Split & \(\ell=2\) & \(12\) & \(1/3\) & \((2,2,2)\)\\
\(\mathbb{HP}^4\) & Nonsplit & \((a,b)=(1,4)\) & \(16\) & \(1/4\) & \((2,2,1,1)\)\\
\hline
\end{tabular}
\end{table}

In \(Q_4\) the two real-side constructions coincide, whereas \(Q_6\)
has two classes with the same rank profile and different curvatures.
The first nonsplit quaternionic model occurs in \(\mathbb{HP}^3\);
it has the same rank profile as the split model but a different curvature.
In particular, rank profiles alone do not distinguish congruence classes.
For comparison with the induced projective normalization, the \(Q_4\)
model has curvature \(1\) for \(\iota^*g_{\rm FS}\), and the two
\(\mathbb{HP}^3\) models have curvatures \(2/7,2/9\) for \(g_G\).
The preceding tables concern only irreducible models. Table~\ref{tab:strong-count}
includes the reducible strongly isotropic immersions, as established
in Corollary~\ref{cor:strong-count}.
\begin{table}[htbp]
\centering\small
\caption{Congruence counts of linearly full strongly isotropic models, including reducible cases.}
\label{tab:strong-count}
\renewcommand{\arraystretch}{1.2}
\begin{tabular}{@{}lccc@{}}
\hline
Target & Irreducible & Reducible & Total\\
\hline
\(Q_{2m}\), \(m\geq1\) & \(m-1\) & \(2\) & \(m+1\)\\
\(\mathbb{HP}^n\), \(n\geq1\) & \(n-1\) & \(2\) & \(n+1\)\\
\hline
\end{tabular}
\end{table}
There are no linearly full strongly isotropic immersions into
odd-dimensional quadrics.

\begin{remark}[Comparison with the earlier classification in \(Q_4\)]
In the strongly isotropic irreducible case of \cite[Theorem~5.7(iii), arXiv:1911.05383v1]{JiaoLiLi2021}, let \(A\) be the first three columns of the
unitary matrix in that description. The zero leading block in
\cite[equation~(4.17) (arXiv:1911.05383v1)]{JiaoLiLi2021}
gives \(A^{\mathsf T}A=0\), while \(A^*A=I_3\).
Thus \((A,\bar A)\) is unitary, and for two such embeddings \(A,A'\)
the matrix \((A',\bar A')(A,\bar A)^*\) is real orthogonal and maps
\(A\) to \(A'\). This explains the single class under our \(O(6)\)
congruence convention, without identifying it with the more restrictive
\(SO(6)\)-equivalence of the earlier discussion.
\end{remark}

\section{Exhaustive algebraic model classification}\label{sec:all-models}

The proof of Theorem~\ref{thm:unified-irreducible-classification} in
Sections~\ref{sec:common}--\ref{sec:classification} does not use the
finite-isotropy classification theorems. Here we remove the
irreducibility and strong-isotropy assumptions. For this purpose
we use as input our finite-isotropy results in the two companion
preprints \cite{JieJiaoQuadric2026,JieJiaoQuaternionic2026},
in the versions specified in the bibliography, together with
the reducible-case structure and classification results
\cite[Proposition~3.1]{JiaoLi2017},
\cite[Proposition~3.7]{BahyWood1991},
\cite[Theorem~4.4(i)]{HeJiao2015} and projective rigidity
\cite{BandoOhnita1987,BoltonEtAl1988}.
The resulting theorem gives exhaustive model families and necessary
and sufficient embedding conditions, rather than an enumeration
of their finite-order congruence moduli.

For \(d\geq1\), write \(v_d(z)=v_0^{(d)}(z)\) for the polynomial
Veronese seed in Subsection~\ref{sec:prelim-frenet}, and put
\[
 c_{d,\ell}=d+2\ell(d-\ell),\qquad
 \mathcal K_A(z,t)=v_d(z)^{\mathsf T}A\,v_d(t)
\]
for a constant \((d+1)\)-by-\((d+1)\) matrix \(A\).
For a nonzero polynomial kernel, ``exact order \(p\)'' means divisibility
by \((t-z)^p\) but not by \((t-z)^{p+1}\) in \(\mathbb C[z,t]\).
In a standard unitary quaternionic basis take \(Jv=\Omega\bar v\),
where \(\Omega=\left(\begin{smallmatrix}0&-I\\ I&0\end{smallmatrix}\right)\).
For our convention \(\omega(v,w)=H(Jv,w)\), the matrix of the bilinear
form is \(-\Omega\); we use \(A=U^{\mathsf T}\Omega U\) to agree with
our finite-order convention. This sign changes neither the kernel's
vanishing order nor contraction and doubled-Gram rank conditions.
With our convention that the Hermitian product is linear in its
second variable, the ordered columns \((U,JU)\) have Gram matrix
\[
 (U,JU)^*(U,JU)=
 \begin{pmatrix}I&\bar A\\ A^{\mathsf T}&I\end{pmatrix}
 =\overline{\begin{pmatrix}I&A\\ A^*&I\end{pmatrix}}.
\]
Here \(JU\) denotes the matrix whose columns are the \(J\)-images
of the columns of \(U\). The two displayed doubled matrices have
the same rank and positivity properties. A contraction means
\(A^*A\leq I\).

\begin{theorem}[Exhaustive algebraic model classification]
\label{thm:all-models}
Let \(f:S^2\to Q_n\) or \(f:S^2\to\mathbb{HP}^n\) be a conformal
minimal immersion of constant Gaussian curvature, with \(n\geq1\).
No irreducibility or isotropy-order assumption is made.
After restricting the target to the smallest constant real or
quaternionic linear span of the image, one obtains a linearly full
immersion in a totally geodesic standard subspace. For a linearly full
immersion (with \(n\) denoting the resulting target dimension), the
following lists are exhaustive, up to the ambient transformations and
reparametrizations stipulated in Definition~\ref{def:congruence}.
Both oriented lifts are included in the quadric case.

\smallskip
\noindent\textbf{I. Complex quadrics.}
\begin{enumerate}
\item \emph{Veronese conjugate pairs.} Set \(N=n+2\). Take an isometric
complex-linear embedding \(U:\mathcal H_d\hookrightarrow\mathbb C^N\),
\(d\geq1\), and a Frenet index \(\ell\), with
\[
 E=UV_\ell^{(d)}\oplus\overline{UV_\ell^{(d)}},
 \qquad K_Q=\frac{2}{c_{d,\ell}}.
\]
The admissible embeddings are described by the symmetric contraction
\(A=U^{\mathsf T}U\) and the fullness condition
\begin{equation}\label{eq:global-real-gram}
 \operatorname{rank}\frac12
 \begin{pmatrix}I+\operatorname{Re} A&\operatorname{Im} A\\
                 \operatorname{Im} A&I-\operatorname{Re} A\end{pmatrix}=N .
\end{equation}
The allowed alternatives are:
\begin{itemize}[leftmargin=2em]
\item \(A=0\), \(0\leq\ell\leq\lfloor d/2\rfloor\).
Then \(n=2d\) and the map is strongly isotropic.
\item \(A\ne0\), and \(\mathcal K_A\) has exact even order \(p\) with
\(2\ell+2\leq p\leq d\), where \(\ell\geq0\).
Then the isotropy order is \(p-2\ell-1\).
\end{itemize}
The map is reducible for \(\ell=0\) and irreducible for \(\ell>0\).
Every symmetric contraction satisfying the displayed conditions is
realized by such an embedding.

\item \emph{Pairs of real Bor\r{u}vka spheres.}
Take \(k,h\geq0\), \(k+h=m\geq1\), \(n=2m\), and use orthogonal
constant real blocks of dimensions \(2k+1\) and \(2h+1\).
Here \(X_0\) means a constant unit vector in a real one-dimensional
block. Then
\[
 E=\mathbb CX_k\oplus\mathbb CX_h,\qquad
 K_Q=\frac{2}{k(k+1)+h(h+1)} .
\]
These maps are strongly isotropic; they are reducible exactly when
one of \(k,h\) is zero. We may take \(k\leq h\).
\end{enumerate}

\noindent\textbf{II. Quaternionic projective spaces.}
\begin{enumerate}
\item \emph{Veronese quaternionic pairs.} Take an isometric complex-linear
embedding \(U:\mathcal H_d\hookrightarrow\mathbb C^{2n+2}\), \(d\geq1\),
and put
\[
 E=UV_\ell^{(d)}\oplus JUV_\ell^{(d)},
 \qquad K_{\mathbb H}=\frac{4}{c_{d,\ell}}.
\]
The admissible embeddings are described by the skew-symmetric contraction
\(A=U^{\mathsf T}\Omega U\) and the fullness condition
\begin{equation}\label{eq:global-symplectic-gram}
 \operatorname{rank}\begin{pmatrix}I&A\\ A^*&I\end{pmatrix}=2n+2.
\end{equation}
The allowed alternatives are:
\begin{itemize}[leftmargin=2em]
\item \(A=0\), \(0\leq\ell\leq\lfloor d/2\rfloor\).
Then \(d=n\) and the map is strongly isotropic.
\item \(A\ne0\), and \(\mathcal K_A\) has exact odd order \(p\) with
\(2\ell+3\leq p\leq d\), where \(\ell\geq0\).
Then the isotropy order is \(p-2\ell-1\).
\end{itemize}
The map is reducible for \(\ell=0\) and irreducible for \(\ell>0\).
Every skew-symmetric contraction satisfying the displayed conditions
is realized by such an embedding.

\item \emph{Middle quaternionic Frenet pairs.} On the single irreducible
module \(\mathcal H_{2n+1}\) with its standard quaternionic structure
\(T_{2n+1}\) of Lemma~\ref{lem:veronese-real-form}, take
\[
 E=V_n^{(2n+1)}\oplus V_{n+1}^{(2n+1)},\qquad
 K_{\mathbb H}=\frac{4}{n(n+2)} .
\]
A quaternionic unitary identification with the target is understood.
These maps are strongly isotropic and reducible.

\item \emph{Two-summand mixed representation models.} Take
\(a,b\geq1\), \(a+b=n+1\), \(b-a\geq2\), and use the orbit
\(E_{a,b}\) in \(\mathcal H_{2a-1}\oplus\mathcal H_{2b-1}\) of
Definition~\ref{def:explicit-double-model}. Its curvature is
\[
 K_{\mathbb H}=\frac{4}{a^2+b^2-1}.
\]
These maps are strongly isotropic, irreducible, and geometrically
nonsplit.
\end{enumerate}
Conversely, every admissible model above gives a constant-curvature
conformal minimal immersion, and inclusions of such models in larger
standard totally geodesic targets yield all non-linearly-full
immersions. All the immersions in the list are totally unramified.
In the strongly isotropic case they are homogeneous.
\end{theorem}

\begin{lemma}[Direct verification of Veronese pairs]\label{lem:global-veronese-pair}
Let \(d\geq1\) and let \(U:\mathcal H_d\to V\) be an isometric complex-linear embedding
and \(L_i=UV_i^{(d)}\). Set \(L_i=0\) outside \(0\leq i\leq d\).
For \(0\leq\ell\leq\lfloor d/2\rfloor\), suppose that the pulled-back bilinear kernel
is either identically zero or of exact order \(2\ell+1<p\leq d\). In the real case take
\(p\) even, and in the quaternionic case take \(p\) odd.
Then \(E=L_\ell\oplus\sigma L_\ell\) is a conformal harmonic immersion
into the corresponding fixed locus, with
\begin{equation}\label{eq:global-veronese-sequence}
 E_j=L_{\ell+j}\oplus\sigma L_{\ell-j}\quad(j\geq0),\qquad
 E_{-j}=\sigma E_j.
\end{equation}
The first rank is one for \(\ell=0\) and two otherwise. The metric is
\(g_G=2c_{d,\ell}g_0\). The isotropy order is infinity for the zero kernel
and \(p-2\ell-1\) otherwise. Every nonterminal outward arrow has its
generic rank everywhere.
\end{lemma}

\begin{proof}
\emph{Cross orthogonality.}
If the kernel is nonzero, write
\(\mathcal K_A(z,t)=(t-z)^p R(z,t)\), with \(R(z,z)\not\equiv0\).
The separate polynomial degrees imply \(p\leq d\). On the diagonal,
\[
 \left.\partial_z^i\partial_t^k\mathcal K_A(z,t)\right|_{t=z}
 =
 \begin{cases}
  0,&i+k<p,\\
  (-1)^i p!R(z,z),&i+k=p.
 \end{cases}
\]
The monic Frenet vectors are triangular combinations of the seed
derivatives, with leading coefficients one. Consequently,
\(L_i\perp\sigma L_k\) for \(i+k<p\); for \(i+k=p\), their pairing
is not identically zero. This follows from the pulled-back bilinear
form, up to the harmless overall sign in the quaternionic convention.
When the kernel is identically zero, all cross pairings vanish.

\emph{Harmonicity and Gauss transforms.}
For \(j\geq0\), put \(i=\ell+j\), \(k=\ell-j\), and let
\(P_j\) be the projection onto the proposed pair
\(L_i\oplus\sigma L_k\), omitting nonexistent lines.
If both lines exist, \(i+k=2\ell\), so they are orthogonal.
The cross-index sums for their adjacent Frenet lines are
\(2\ell-1\) and \(2\ell+1\), both strictly below \(p\) in the
nonzero-kernel case. All these cross pairings also vanish in the
zero-kernel case. Thus the pair's induced connection preserves each
summand, by the two derivative equations in \eqref{eq:P19}.
We use the monic Frenet vectors \(f_i\) in the embedded Veronese
sequence, with \(h_i=H(f_i,f_i)\), and the same \(\lambda_i\) as in
\eqref{eq:P19}. Since \(\sigma\) is constant and antilinear,
\(\partial(\sigma f_k)=\sigma(\bar\partial f_k)\).
In particular, the backward Frenet equation
\(\bar\partial f_k=-\lambda_{k-1}f_{k-1}\) yields
\(\partial(\sigma f_k)=-\lambda_{k-1}\sigma f_{k-1}\),
as \(\lambda_{k-1}\) is real. On the affine chart the forward
second fundamental form is
\[
 A'_{E_j} f_i=f_{i+1},\qquad
 A'_{E_j}(\sigma f_k)=-\lambda_{k-1}\sigma f_{k-1}.
\]
The corresponding \((0,1)\)-derivatives in the domain of the arrow
are
\[
 \nabla_{\bar z}^{E_j} f_i=0,\qquad
 \nabla_{\bar z}^{E_j}(\sigma f_k)
       =(\bar\partial\log h_k)\sigma f_k.
\]
The induced connection on the orthogonal complement satisfies
\[
 \nabla_{\bar z}^{E_j^\perp} f_{i+1}=0,\qquad
 \nabla_{\bar z}^{E_j^\perp}(\sigma f_{k-1})
       =(\bar\partial\log h_{k-1})\sigma f_{k-1}.
\]
Indeed, the other term in each ambient backward derivative belongs
to \(L_i\) or \(\sigma L_k\), respectively, and is removed by
\(I-P_j\). For the first summand these identities give
\((\nabla_{\bar z} A'_{E_j})f_i=0\). For the second, the
coefficient of \(\sigma f_{k-1}\) in
\((\nabla_{\bar z} A'_{E_j})(\sigma f_k)\) is
\[
 -\bar\partial\lambda_{k-1}
 +\lambda_{k-1}\bar\partial\log(h_k/h_{k-1})=0.
\]
This is precisely the identity \(\lambda_{k-1}=h_k/h_{k-1}\).
If a summand or its outgoing arrow is absent, its equation is
omitted; in particular the forward derivative of a terminal
line has no normal component. The one-line tail satisfies the
same first-summand calculation. The two outgoing lines, when
present, are orthogonal by their cross-index sum \(2\ell\).
Hence each nonzero proposed pair is harmonic, by the holomorphicity
criterion for the second fundamental form, and its forward Gauss
transform is the next proposed pair. Starting at \(E_0\), this
proves \eqref{eq:global-veronese-sequence} for the positive sequence;
antiunitarity gives the negative sequence. The calculation uses
only the orthogonality within a pair and between consecutive
pairs, not that of more distant layers.

\emph{Metric, rank, and global extension.}
At the center the two forward normal derivatives have orthogonal
images, as do the two backward normal derivatives. Within each
individual domain line its forward and backward normal directions
are orthogonal by the scalar Frenet equations. Thus the trace
Hopf differential vanishes, and the projection metric is the sum
of the two line metrics in \eqref{eq:P20}. Using
\eqref{eq:prelim-veronese}, this gives
\(g_G=2c_{d,\ell}g_0>0\), so the map is an immersion.
Since the standard nonterminal coefficients
\[
 \lambda_i^{(d)}=(i+1)(d-i)(1+|z|^2)^{-2},
 \qquad 0\leq i<d,
\]
are positive, the rank is the number of nonzero outgoing
summands, in particular one at the center for \(\ell=0\) and
two for \(\ell>0\). At infinity use \(\zeta=1/z\) and the holomorphic
seed lift \(\widetilde v_d(\zeta)=\zeta^dv_d(1/\zeta)\).
It is the standard Veronese seed with its coordinates reversed:
\[
 \widetilde v_d(\zeta)
 =\sum_{q=0}^d\sqrt{\binom dq}\,\zeta^{d-q}e_q,
 \qquad
 \widetilde v_d^{(k)}(0)=k!\sqrt{\binom dk}\,e_{d-k}
 \quad(0\leq k\leq d).
\]
These derivatives are linearly independent, so its osculating
flag is regular at \(\zeta=0\). Its saturated Frenet lines agree
with the original lines on the overlap. For a nonzero kernel,
the transformed kernel satisfies
\begin{align*}
 \widetilde{\mathcal K}_A(\zeta,\eta)
 &=\zeta^d\eta^d\mathcal K_A(1/\zeta,1/\eta)\\
 &=(\zeta-\eta)^p\zeta^{d-p}\eta^{d-p}R(1/\zeta,1/\eta).
\end{align*}
Because the degree of \(R\) in each variable is at most \(d-p\),
the remaining factor is polynomial and its diagonal restriction
is not identically zero. Thus the exact order along the diagonal
is unchanged under passage to the second chart.
The Frenet equations therefore apply in this chart as well.
Moreover,
\[
 (1+|z|^2)^{-2}|dz|^2=(1+|\zeta|^2)^{-2}|d\zeta|^2.
\]
All nonterminal coefficients have positive tensor norm there,
so the arrows have their generic ranks also at infinity. The
orthogonality and harmonicity identities extend globally through
these smooth saturated bundles.

\emph{First return.}
For a nonzero kernel, the only possible cross pairing of the
positive pair with the center at distance \(j<p-2\ell\)
has index sum \(2\ell+j\) or \(2\ell-j\), hence vanishes.
Same-chain pairings vanish for distinct indices. At
\(j=p-2\ell\), the pairing of \(L_{\ell+j}\) and \(\sigma L_\ell\)
is not identically zero. The former line exists since
\(\ell+j=p-\ell\leq d\). This proves the isotropy order
\(p-2\ell-1\). For the zero kernel the two constant spanning
spaces are mutually orthogonal, giving strong isotropy.
Finally, \(\sigma E=E\), so the center defines a map into the
corresponding totally geodesic fixed locus (with either oriented
lift in the real case).
\end{proof}

\begin{proof}[Proof of Theorem~\ref{thm:all-models}]
First let \(E\) be the complex two-plane map associated with the
immersion. Its smallest constant complex spanning space is invariant
under \(C\) or \(J\), respectively, and is the complexification of a
real subspace or the complex realization of a quaternionic subspace.
The corresponding smaller quadric (with its orientation) or
quaternionic projective space embeds totally geodesically and
isometrically in the target, in the metric conventions of
Subsection~\ref{sec:prelim-models}. Thus the factor map is a linearly
full immersion with the same curvature. Its saturated Gauss layers,
ranks, and orthogonality relations agree with those in the larger
ambient space, since differentiation preserves the constant subspace.
It suffices to classify the linearly full case. For a nonconstant
map the first forward rank is either one or two: rank zero in one
direction forces rank zero in both by antiunitarity and hence
constancy. The remaining dichotomy is finite isotropy order versus strong
isotropy. The parity and positivity of finite orders established in
Subsection~\ref{sec:prelim-gauss} exclude any additional first-return
case.

\emph{Real case.}
For a reducible map, \cite[Proposition~3.1]{JiaoLi2017} gives either
a real middle projective harmonic line and a constant line, or a
real mixed pair with a holomorphic isotropic projective line.
The projective line has constant curvature for its induced metric.
By \cite{BandoOhnita1987,BoltonEtAl1988}, in its own full span it is
a standard Veronese line, up to a unitary embedding and a spherical
coordinate. In the first case reality identifies the real middle
line with a standard Bor\r{u}vka sphere by the real-structure
argument of Lemma~\ref{lem:real-structure-uniqueness}. The constant
complementary line is conjugation invariant, so it has a real unit
generator. Fullness gives \(n=2m\) and the family I(2) with one
constant factor. In the second case \(E=L\oplus\bar L\) with
\(L=UV_0^{(d)}\); its holomorphic lift satisfies \(B(L,L)=0\), equivalently
\(\mathcal K_A(z,z)=0\).
If the kernel is zero then \(A=0\), because the seed coefficients
span \(\mathcal H_d\). Otherwise symmetry makes its exact order
a positive even integer \(p\geq2\); its separate degrees bound
\(p\leq d\).

Lemma~\ref{lem:global-veronese-pair} gives the converse, metric, first
return order, and total unramifiedness of all these mixed pairs.

For an irreducible map of finite order \(2s+1\),
\cite[Theorem~1.1, Proposition~8.1 and Corollary~8.2]{JieJiaoQuadric2026}
gives family I(1) with positive \(\ell\) and
\(p=2(\ell+s)+2\), with the converse and the stated curvature also following from Lemma~\ref{lem:global-veronese-pair}.
For strongly isotropic irreducible maps,
Theorem~\ref{thm:unified-irreducible-classification} gives the same
family with \(A=0,\ell>0\), or I(2) with both indices positive.
If one factor is constant, take \(k=0,h=m\). The noncentral layers
are precisely \(E_j=U_2V_{m+j}^{(2m)}\) for \(0<|j|\leq m\), where
\(U_2\) is the identification of the second real block with the
standard real form. The constant first line has zero derivative,
so the projection is block diagonal with a constant rank-one block
and the harmonic middle Veronese line. Its metric is
\(2m(m+1)g_0\), and the positive standard Frenet coefficients in
\eqref{eq:prelim-veronese} give a rank-one first arrow and total unramifiedness. This includes
\(m=1\).

For completeness, the real Gram realization in
\cite[Proposition~8.1]{JieJiaoQuadric2026} applies also to the reducible
case. For \(U=X+iY\), the matrix on the left in
\eqref{eq:global-real-gram} is \([X\ Y]^{\mathsf T}[X\ Y]\).
It is positive semidefinite for a symmetric contraction \(A\), and
a real Gram factorization realizes \(U^*U=I\), \(U^{\mathsf T}U=A\).
Its rank is the dimension of the real span. The Veronese line at any
index spans \(U\mathcal H_d\), by the Frenet equations, so the full real
span of the two-plane map is exactly the column span of \([X\ Y]\).
This proves the realization and fullness conditions, including \(A=0\).

\emph{Quaternionic case.}
For every finite isotropy order \(2s\), including reducible maps,
\cite[Theorem~1.1, Proposition~8.2 and Theorem~8.3]{JieJiaoQuaternionic2026}
gives family II(1) with \(A\ne0\), \(p=2(s+\ell)+1\), and
\(\ell=0\) exactly in the reducible case. Its degree bound
\(2(s+\ell)+1\leq d\leq2n+1\) and depth bound \(s+\ell\leq n\)
are equivalent to the above constraints for a realizing embedding.
For completeness, the quaternionic Gram realization can be
seen directly. On \(\mathbb C^{d+1}\oplus\mathbb C^{d+1}\) give
the standard coordinate vectors the semidefinite Hermitian
Gram matrix
\[
 M=\begin{pmatrix}I&\bar A\\ A^{\mathsf T}&I\end{pmatrix}.
\]
It is positive semidefinite by \(A^*A\leq I\), using the Schur
complement and entrywise conjugation of the doubled matrix in
\eqref{eq:global-symplectic-gram}. The antilinear map
\(\mathcal J(u,v)=(-\bar v,\bar u)\) has square \(-I\).
Writing \(S=\left(\begin{smallmatrix}0&-I\\ I&0\end{smallmatrix}\right)\),
the identity \(S^*MS=\bar M\) follows from
\(A^{\mathsf T}=-A\); hence \(\mathcal J\) preserves this form
antiunitarily and preserves its radical. The quotient by
\(\ker M\) is a positive definite quaternionic Hermitian space
of complex dimension \(\operatorname{rank}M=2n+2\).
The first coordinate block gives an isometric complex-linear
embedding \(U\), and the second gives its \(J\)-images under
a quaternionic unitary identification with \(V\).
Their cross Gram block is \(\bar A\), which, by the convention
above, gives \(U^{\mathsf T}\Omega U=A\).
The two blocks span the quotient. Since each Veronese line
spans \(U\mathcal H_d\) as its parameter varies, the same rank
is the complex dimension of the quaternionic span of the model.
This proves realizability and fullness, including \(A=0\), when
the blocks are mutually orthogonal and \(d=n\).
The converse, metric and total unramifiedness follow from
Lemma~\ref{lem:global-veronese-pair}.

For strongly isotropic reducible maps the classical mixed-pair and
Frenet-pair structure theorem \cite[Proposition~3.7]{BahyWood1991}
(see also \cite[Section~4]{FeiHe2017}) leaves two possibilities; their classification is also contained in
\cite[Propositions~3.1--3.2 and Theorem~4.4(i)]{HeJiao2015}.
We give the short reduction in our notation. For a mixed pair
\(E=L_0\oplus JL_0\) with holomorphic seed, the positive chain is
\(L_1,\ldots,L_d\): the successive forward images are the projective
ones, since \(G'(L_0)\perp JL_0\) and the second summand has no forward
normal derivative. Strong isotropy gives \(L_i\perp JL_0\) for all
\(i\), including zero. At each point the full projective Frenet
lines \(L_0,\ldots,L_d\) span the constant complex space \(W\) of
the seed, so \(W\perp JL_0\) pointwise. As the lines \(JL_0\) span
\(JW\), this yields \(W\perp JW\). The metric is twice the seed's projective metric,
so constant curvature forces a Veronese seed by projective rigidity.
Fullness gives \(d=n\), yielding II(1) with \(\ell=0,A=0\).
Lemma~\ref{lem:global-veronese-pair} gives its converse.

For a quaternionic Frenet pair the seed is full in \(\mathbb C^{2n+2}\),
and \(J L_i=L_{2n+1-i}\). The center is \(L_n\oplus L_{n+1}\);
its metric is
\[
 g_G(E)=(\lambda_{n-1}+\lambda_{n+1})|dz|^2
       =2\lambda_{n+1}|dz|^2,
\]
since the two outer arrows have equal norms by the symmetry.
In a round coordinate put \(\rho=(1+|z|^2)^{-2}\).
The constant-curvature metric gives
\(\lambda_{n+1}=c\rho\) with \(c>0\). By \eqref{eq:P19},
\[
 \mathcal D\log\lambda_{n+1}
 =-2\rho
 =\lambda_{n+2}-2\lambda_{n+1}+\lambda_n,
 \qquad
 \lambda_n+\lambda_{n+2}=(2c-2)\rho.
\]
By \eqref{eq:P21} this is exactly the identity
\[
 \mathcal D\log(\mathcal N_n\mathcal N_{n+2})
       =(2c-2)\rho.
\]
Apply Lemma~\ref{lem:many-round-norm-factors} to the two saturated
norms \(\mathcal N_n,\mathcal N_{n+2}\). When \(n=1\), the terminal osculating
index is \(d=3\), and our convention is
\(\mathcal N_{n+2}=\mathcal N_3=1\), \(\lambda_3=0\).
Each norm is round by the lemma, so \(\lambda_n\) is round by
\eqref{eq:P21}. These consecutive densities are positive multiples
of \(\rho\): each is the squared norm of a generically nonzero
arrow. The Toda equation then propagates roundness to both ends.
The resulting coefficient recurrence, with
\(\lambda_{-1}=\lambda_{2n+1}=0\), gives
\(\lambda_j=(j+1)(2n+1-j)\rho\).
The seed is therefore Veronese by the polarization argument in
Proposition~\ref{prop:synchronized-projective-rigidity}. The
antiunitary structure is the standard one up to phase: after unitary
identification both structures take each Frenet line to the same
reversed line, so their unitary quotient fixes all seed lines. A
unitary map fixing a connected full projective curve fixes its
vectors by a single scalar (the curve lies in one eigenspace).
Changing the unitary identification by a constant phase removes this
scalar. Thus the model is II(2).

Conversely its complete outward layers are
\[
 E_j=V_{n+1+j}^{(2n+1)},\qquad E_{-j}=V_{n-j}^{(2n+1)},
 \quad 1\leq j\leq n,
\]
with zero layers thereafter. The external arrows of the central pair
are the Frenet arrows of \eqref{eq:P19}. In the central induced connection the
internal arrow joins the two middle lines; its contribution to the
holomorphicity equation of the outgoing arrow vanishes because
that outgoing arrow annihilates the first line and the internal
\((0,1)\)-arrow takes the second line into the first. The scalar
Frenet equation \eqref{eq:P19} therefore proves harmonicity, and the orthogonal
normal directions give conformality. All nonzero external arrows
are nowhere zero by \eqref{eq:prelim-veronese}. The two outward squared norms are
\(n(n+2)/(1+|z|^2)^2\), giving \(g_G=2n(n+2)g_0\) and the claimed
quaternionic curvature. The standard representation supplies
homogeneity and linear fullness. This argument includes \(n=1\).
Finally, Theorem~\ref{thm:unified-irreducible-classification} gives
II(1) with \(A=0,\ell>0\), or II(3), for strongly isotropic irreducible
maps. The standard representations exhibit homogeneity in all the
strongly isotropic cases. This accounts for every possibility and
proves the asserted converse.
\end{proof}

\begin{remark}[Algebraic completeness and congruence]\label{rem:global-moduli}
The theorem is an exhaustive model description with necessary and
sufficient embedding conditions. In the two Gram descriptions,
equality of the matrices in a fixed source basis is equivalent
to congruence of the realizing embeddings by \(O(n+2)\) or \(Sp(n+1)\),
respectively, as follows from the real or doubled quaternionic Gram
factorization in the cited finite-order papers. Choices of seed phase,
parameter, and lift may create further identifications, so this is
not a claim that the residual finite-order moduli spaces have been
explicitly enumerated. The two real strongly isotropic types have
the coincidence specified in Theorem~\ref{thm:unified-irreducible-classification}.
In particular, projective Veronese rigidity does not require its
ambient unitary representation to preserve the real or quaternionic
structure of the target. Nonhomogeneous Veronese embeddings in quadrics are known \cite{JiaoLiLi2021,JiaoLiQ6_2024}; the quaternionic embedding problem is also studied in \cite{JiaoXuXin2022}. Homogeneity for
the strongly isotropic models and the exact congruence counts in
Theorem~\ref{thm:unified-irreducible-classification} should not be
confused with a homogeneity assertion for every finite-order model.
\end{remark}

\begin{corollary}[Strongly isotropic congruence counts]\label{cor:strong-count}
For \(m,n\geq1\), the number of linearly full strongly isotropic
constant-curvature conformal minimal two-spheres up to congruence is
\(m+1\) in \(Q_{2m}\) and \(n+1\) in \(\mathbb{HP}^n\). There are no
linearly full strongly isotropic such immersions in odd-dimensional
quadrics.
\end{corollary}
\begin{proof}
The irreducible lists are those of
Theorem~\ref{thm:unified-irreducible-classification}. For the
reducible strongly isotropic maps, use the classical structure
theorems \cite[Proposition~3.1]{JiaoLi2017} and
\cite[Proposition~3.7]{BahyWood1991} together with the
strong-isotropy cases of the proof of
Theorem~\ref{thm:all-models}. In the real mixed-pair case
strong isotropy forces the kernel to vanish, so the two
constant spanning blocks are orthogonal; the other real case
has a constant Bor\r{u}vka block. In the quaternionic case
the two possibilities are the orthogonal Veronese pair and
the middle Frenet pair proved above. Thus precisely two
reducible classes are added in each even-dimensional quadric
or quaternionic projective space, without using either
finite-isotropy classification theorem. In \(Q_{2m}\)
the two reducible curvatures are \(2/m\) and \(2/[m(m+1)]\);
in \(\mathbb{HP}^n\) they are \(4/n\) and \(4/[n(n+2)]\).
These distinguish the reducible classes, while the first-arrow rank
separates them from the irreducible classes. The orthogonal-block
and standard real or quaternionic identifications give uniqueness
for each of the two reducible classes. For \(m=1\) or \(n=1\)
the irreducible list is empty. The parity restriction for strongly
isotropic quadrics follows from the even-dimensional irreducible
classification and the two reducible block forms.
\end{proof}

\Needspace{6\baselineskip}
\section*{AI Assistance Statement}
The final logical structure of the proof was determined entirely by the authors. AI's role in this process was limited to iterative suggestions and draft generation. The authors verified and corrected every step individually and can independently justify each one. In addition, AI assisted with the writing and revision of this paper.

\bibliographystyle{amsplain}
\bibliography{references}

\end{document}